\documentclass[a4paper, 10pt]{amsart}
\usepackage[top=3cm,bottom=3cm,left=2.5cm,right=2.5cm]{geometry}
\usepackage[format=plain, font=footnotesize]{caption}

\usepackage[normalem]{ulem}
\usepackage{diagbox}

\usepackage{graphicx, amsthm, amsfonts , amssymb, amsmath, bbold,xcolor,shuffle}
\usepackage{mathrsfs}
\usepackage[colorlinks=true,linkcolor=teal,urlcolor=blue,citecolor=teal]{hyperref}
\usepackage{comment}
\usepackage{float}
\usepackage{tikz}
\usepackage{tikz-cd}
\usepackage{tikz-3dplot}
    \tdplotsetmaincoords{70}{120} 
    \tdplotsetrotatedcoords{0}{0}{0} 

\usepackage{caption}
\usepackage{subcaption}

\usepackage{cleveref}
\usepackage{enumitem}

\usepackage{array}
\newcolumntype{P}[1]{>{\centering\arraybackslash}p{#1}}

\usepackage{algorithm}
\numberwithin{equation}{section}
\numberwithin{figure}{section}

\newcommand{\Lie}{\mathrm{Lie}}

\DeclareMathOperator{\ordbar}{\text{\textbf{\bf OrdBar}}}
\DeclareMathOperator{\BBar}{\text{\textbf{\bf Bar}}}
\DeclareMathOperator{\Bbar}{\text{\textbf{\bf Bar}}}

\newcommand{\Sym}{\mathop{\rm Sym}\nolimits}
\newcommand{\RR}{\mathbb R}

\newcommand{\CC}{\mathbb C}
\newcommand{\R}{\mathbb R}
\newcommand{\C}{\mathbb C}
\newcommand{\N}{\mathbb N}

\newcommand{\de}{\mathrm{d}}
\newcommand{\VV}{\mathcal V}
\newcommand{\LL}{\mathcal L}
\newcommand{\EE}{\mathcal E}
\newcommand{\NN}{\mathcal N}
\newcommand{\U}{\mathcal U}
\newcommand{\ot}{\otimes}

\newcommand{\rk}{\text{rk}}

\newtheorem{theorem}{Theorem}[section] 

\newtheorem{lemma}[theorem]{Lemma}
\newtheorem{corollary}[theorem]{Corollary}

\newtheorem{proposition}[theorem]{Proposition}
\newtheorem{conjecture}[theorem]{Conjecture}

\theoremstyle{definition}
\newtheorem{remark}[theorem]{Remark}
\newtheorem{example}[theorem]{Example}
\newtheorem{definition}[theorem]{Definition}

\usepackage{listings}
\lstdefinelanguage{code}{
basicstyle=\small\ttfamily,
alsoletter=",
classoffset=1,
keywords={gb, eliminate, saturate, diff, degree, flatten, apply, dim, kernel, tensor, product, betti},
keywordstyle={\color{teal}},
classoffset=2,
morekeywords={from, to, list, terms, toList, entries, for, end, if, return},
keywordstyle={\color{blue}},
classoffset=3,
morekeywords={QQ},
keywordstyle={\color{frenchplum}},
classoffset=4,
morekeywords={ideal, matrix, gens},
keywordstyle={\color{teal}},
xleftmargin=1.5cm,
xrightmargin=1em,
columns=fullflexible,
keepspaces=true,
stepnumber=1,
numbers=none,
captionpos=b,
showspaces=false,
frame=none
}

\definecolor{weborange}{RGB}{255,165,0}

\definecolor{darkgray}{rgb}{.4,.4,.4}
\definecolor{darkteal}{RGB}{0, 128, 128} 

\newcommand{\fra}[1]{{\color{orange}{\bf FG}: #1}}
\newcommand{\vincent}[1]{{\color{red}{\bf VG}: #1}}
\newcommand{\pp}[1]{{\color{darkteal}{\bf PP}: #1}}

\title{Signature varieties of persistence paths}

\author{\textsc{Vincenzo Galgano, Francesco Galuppi, Pierpaola Santarsiero}}

\AtEndDocument{
    \vspace{2mm}
    \hrule
    \vspace{2mm}
    
    \noindent {\small (V. Galgano)} \textsc{\footnotesize Max Planck Institute of Molecular Cell Biology and Genetics, Dresden, Germany; Faculty of Mathematics, Technische Universität Dresden, Germany}; {\small \textit{E-mail address:} {galgano@mpi-cbg.de}; ORCID: \texttt{0000-0001-8778-575X}}\\

    \noindent {\small (F. Galuppi)} \textsc{\footnotesize Faculty of Mathematics, Informatics, and Mechanics, University of Warsaw, Banacha 2, 02-097 Warsaw, Poland}; {\small \textit{E-mail address}: {galuppi@mimuw.edu.pl}; ORCID: \texttt{0000-0001-5630-5389} }\\

    \noindent {\small (P. Santarsiero)} \textsc{\footnotesize Faculty of Mathematics, Informatics, and Mechanics, University of Warsaw, Banacha 2, 02-097 Warsaw, Poland}; {\small \textit{E-mail address}: {p.santarsiero@uw.edu.pl}; ORCID: \texttt{0000-0003-1322-8752 }}\\
 }

\begin{document}

\begin{abstract}
In topological data analysis, barcodes are set of intervals characterizing some topological features of point clouds. There are several ways to associate a path to a barcode, called persistence maps. The resulting persistence paths carry different information of the original features, and are employed to analyze the point cloud via machine learning methods. Some persistence maps are preferable for being faithful descriptors, whereas other ones for their computational efficiency. 
In this paper we study these paths by looking at their signature tensors. In particular, we consider the signature varieties of these classes of paths, namely of naive, landscape and envelope persistence paths. We study the geometry of these varieties, specifically their dimension and the number of their irreducible components.
\end{abstract}

\maketitle




\section{Introduction}\label{section: intro}
A \emph{path} is a function $X:[0,1]\to\R^d$, which we assume to be continuous and piecewise $C^1$. 
Given a positive integer $k$, the \emph{$k$-th signature} of $X$ is an order $k$ tensor $\sigma^{(k)}(X)\in (\R^d)^{\otimes k}$ whose $(i_1,\dots,i_k)$-th entry is the iterated integral
\begin{equation}\label{defin di signature con gli iterated integrals}
\sigma^{(k)}(X)_{i_1,\dots,i_k}=\int_{0}^{1}\int_{0}^{t_k}\dots\int_{0}^{t_3}\int_{0}^{t_2}\dot{X}_{i_1}(t_1)\cdots\dot{X}_{i_k}(t_k)\de t_1\cdots \de t_k\in\R.
\end{equation}
By convention $\sigma^{(0)}(X)=1$. The \emph{signature} of $X$ is the sequence $\sigma(X)=(\sigma^{(k)}\mid k\in\N)$ and it contains information on the geometry of $X$. For instance, as pointed out in \cite{AFS19} and \cite[Section 5.1]{DE-FT2020}, the first signature $\sigma^{(1)}(X)=X(1)-X(0)\in \R^d$ is just the difference between the endpoints, while in the matrix $\sigma^{(2)}(X)$ we can read the \emph{Lévy area} of $X$. In fact, higher order signature tensors provide more and more features of the paths and \cite[Theorem 4.1]{chenuniqueness} proves that $\sigma(X)$ encodes all essential information about $X$. Therefore signature tensors are useful tools in many different areas, including medical statistics \cite{medical}, quantum field theory \cite{quantumfield}, 
machine learning \cite{machine} and cybersecurity \cite{cyber}. In \cite{GalHarTol}  the authors propose a new stable pipeline vectorising barcodes via discrete signature tensors and apply it to analyze the geometry of a knotted protein dataset.
 A relevant application for us is introduced in \cite{CNO2020}. They illustrate  several ways to turn persistent homology barcodes into paths, and use signatures to extract their features. These methods match or outperform state-of-the-art techniques in texture, orbit or shape recognition. 

A first algebro-geometric perspective on signature tensors appears in \cite{AFS19}. One idea is to fix the order $k$ of the signature and to look at the Zariski closure of the set of all $k$-th signatures of paths: 
this defines 
\[\U_{d,k}^\circ=\{\sigma^{(k)}(X)\mid X \mbox{ is a path in }\R^d\}\subseteq (\R^d)^{\ot k}.
\]
Its closure $\U_{d,k}$ is called the \emph{universal variety} of $(\R^{d})^{\ot k}$. The geometric properties of $\U_{d,k}$, including for instance its dimension, degree, equations and singular locus, can be translated in the language of paths and give valuable information on how to reconstruct a path from its $k$-th signature \cite[Section 6.2]{AFS19}, or on how to find explicit examples of paths with special features \cite[Section 5.3]{AFS19}.

Since practical applications often require special classes of paths, it is  useful to consider the corresponding subvarieties of $\U_{d,k}$. Already \cite{AFS19} exhibits the first examples: piecewise linear paths with fixed number of steps, or polynomial paths of fixed degrees. In \cite{roughveronese} we find a study of the signature variety of rough paths, that is a large class of paths relevant to stochastic analysis. In  \cite{splines} the focus is on the signature variety of splines, while \cite{CGM} is about axis-parallel paths. The goal of this paper is to apply this approach to the classes of \emph{persistence paths} introduced in \cite{CNO2020}. Our aim is to provide a geometric way to describe these families of paths by systematically studying the corresponding signature varieties.


\subsection*{Overview of our contributions} 

An \textit{$m$-barcode} is a tuple  of intervals $$B=([b_1,d_1), \dots , [b_m,d_m)),
$$
where $b_i< d_i$ are 
real numbers. We denote by $\BBar_{m}$ the set of barcodes with at most $m$ intervals. There are several ways to define a path from a barcode. One of the goals of \cite{CNO2020} is to study advantages and disadvantages of each of these constructions in terms of universality, stability, complexity and their performance in standard benchmark tasks. Our viewpoint is different. Whenever we fix the number $m$ of the intervals and the order $k$ of the signature, each embedding gives rise to a signature variety, which is the closure of the image of the corresponding algebraic map $\Bbar_m\to (\R^d)^{\ot k}$. We consider three maps -- the naive, the landscape and the envelope map\footnote{These are called \emph{embeddings} in \cite{CNO2020}. We prefer to call them maps, because not all of them are injective.} -- and the three corresponding families of signature varieties. We set aside two other maps, namely the Euler and Betti, since the former gives paths in $\mathbb{R}$, which are not suited to be studied with signature methods, while the latter is highly non-injective and produces zero-dimensional signature varieties. For each of the three selected maps, we study properties of the class of paths, such as number of steps, presence of tree-like excursions and closure under concatenation, inversion and translation of the barcode; properties of the corresponding signature, such as its injectivity; and properties of the variety, such as its dimension and the number of its components. 
\begin{itemize}
\item \emph{Naive persistent map.} For naive persistence paths our main results are \Cref{algo:recover m-barcode from naive matrix} and \Cref{thm: the naif embedding è iniettivo per ogni k}. Given an $m\times m$ matrix $M$, the algorithm determines whether $M$ is the second signature of a naive persistence path and, if this is the case, explicitly reconstruct one such barcode
. In the theorem we prove the injectivity of the signature maps and we compute the dimension of each irreducible component of the signature varieties of naive persistence paths for every $m$ and every $k$. 
\item \emph{Landscape persistent map}. Landscape paths are a bit more difficult to treat because, as we describe in \Cref{section: landscapes}, they are all loops. This means that their first signature carries no information, and as a consequence their $k$-th signature does not determine their $(k-1)$-th signature, preventing us from fully take advantage of the induction argument we applied for naive paths. Nevertheless 
we prove that for $m=2$ the signature variety is irreducible, we give a sharp bound on its dimension and in \Cref{proposition: risultati landscape variety m=2} we prove that the bound is attained for infinitely many values of $k$.
\item \emph{Envelope persistent map}.
Envelope persistence paths form a semi-algebraic Zariski dense subset of piecewise polynomial paths. After closure, the envelope signature variety coincides with the piecewise linear signature variety, see \Cref{remark: envelope e' pwl}. Therefore the algebro-geometric properties of the signature varieties are not enough to distinguish between envelope paths and piecewise linear paths. I
n \Cref{corollary: injectivity and dimensnion of envelope variety for m=2} we 
describe every fiber of the signature map of envelope persistence paths
. In doing so we fix a mistake in \cite[Corollary 6.17]{AFS19} and we provide a counterexample to \cite[Conjecture 6.12]{AFS19}, see \Cref{remark: AFS 612 is wroooong}.
\end{itemize}

In our  investigation we rely on the algebraic software \texttt{Macaulay2} \cite{M2} to run small experiments and compute first examples. The code accompanying some relevant computations is in \Cref{section: M2}.

\begin{remark} The three kinds of persistence paths that we study in this paper are not the only ones. 
The Betti and Euler persistence paths can be enhanced with \emph{hyperparameters}, like in \cite[Section 5.1]{CNO2020} in order to make their signature varieties more interesting from a geometric viewpoint.
A possible generalization is to consider \emph{discrete signatures} instead of classic signatures as in \cite{GalHarTol}, where the authors analyze stability and computability of discrete signatures of time-series defined by persistence landscapes.  
Further directions include extending these constructions and results from barcodes (1-parameter persistence modules) to multiparameter persistence modules, whose classification is \textit{wild} in the representation-theoretic sense of Gabriel's Theorem for quivers. In this setting paths are replaced by \emph{membranes}, that is, maps  $[0,1]^h\to \R^d$. Their signature tensors are introduced in \cite{membranes}. \end{remark}

\subsection*{Preliminary notions}
If $X:[0,1]\to \R^d$ is a
path, then its \emph{inverse} is the path $\overleftarrow{X}:[0,1]\to \R^d$ defined by $$\overleftarrow{X}(t)=X(1-t).$$
If $Y:[0,1]\to \R^d$ is another 
path, then the \emph{concatenation} of $X$ and $Y$ is the path $X\sqcup Y:[0,1]\to\R^d$ defined by 
\[(X\sqcup Y)(t)=\begin{cases}X(2t) & \mbox{ if } t\in \left[0,\frac12\right]\\X(1)-Y(0)+Y(2t-1) & \mbox{ if } t\in \left[\frac12,1\right].\end{cases}\]
The following formula to compute the signature of a concatenation has been proven in \cite[Theorem 2.1]{chen1957integration}.
\begin{theorem}[Chen's identity]\label{them: concatenation theorem} Let $k\in\N$. If $X,Y:[0,1]\to \R^d$ are paths, then
\begin{equation}\label{chen identity}
\sigma^{(k)}(X\sqcup Y)=\sum_{i=0}^k\sigma^{(i)}(X)\otimes \sigma^{(k-i)}(Y).
\end{equation}
\end{theorem}
Following \cite[Definition 3.1]{chenuniqueness}, we say that a path $X$ contains a \emph{tree-like excursion} if there exist paths $X_1,X_2,X_3$ such that $X$ can be written as a concatenation $X=X_1\sqcup X_2\sqcup\overleftarrow{X_2}\sqcup X_3$. In other words, there is a subpath of $X$ that travels along a certain arc and then comes back along the same arc. By \cite[Theorem 4.1]{chenuniqueness}, the signature $\sigma(X)$ identifies the path $X$ up to translation, reparameterization and tree-like excursion.

All the classes of persistence paths we consider in this paper are piecewise linear, so we recall here the definition. A path $X:[0,1]\to\R^d$ is a \emph{segment} if there exists a vector $v\in \R^d$ such that $X$ is equivalent to the path
$t\mapsto tv$ 
up to reparameterization and tree-like excursion.
By applying \eqref{defin di signature con gli iterated integrals} it is possible to see that the $k$-th signature of this segment is
\begin{equation}\label{eq: signature of a segment}
\sigma^{(k)}(X)=\frac{v^{\ot k}}{k!}.
\end{equation}
A path $X$ is \emph{piecewise linear} if there exist segments $X_1,\dots,X_s$ such that $X=X_1\sqcup\dots\sqcup X_s$. In this case, then by combining \Cref{them: concatenation theorem} and \Cref{eq: signature of a segment} we obtain the $k$-th signature of a piecewise linear path as 
\begin{equation}\label{eq: weak naif bound on the rank of a pw linear path}
    \sigma^{(k)}(X_1\sqcup\dots\sqcup X_s)=\sum_{a_1+\cdots+a_s=k}
\frac{\sigma^{(1)}(X_1)^{\ot a_1}\ot\cdots\ot\sigma^{(1)}(X_s)^{\ot a_s}}{a_1!\cdot\cdots\cdot a_s!}.
\end{equation}

In this paper we  make use of a construction introduced in \cite[Section 6]{AFS19} that shows that, up to a certain extent, higher-order signatures determine lower-order ones. We outline it here for future reference.
\begin{remark}\label{remark: dalla k-signature alla k-1-signature}
If $w=i_1i_2\cdots i_k$ is a \emph{word} -- that is a tuple of indices -- of length $k$ in the alphabet $\{1,\dots,d\}$, we denote by 
$
\sigma(X)_w=\sigma^{(k)}(X)_{i_1,i_2,\dots,i_k}$ the $(i_1,i_2,\dots,i_k)$-th entry of the $k$-th signature of $X$. Let $X:[0,1]\to\R^d$ be a path. Suppose  that we know $\sigma^{(h)}(X)$ and $\sigma^{(k)}(X)$ for some $h<k$. Assume that we additionally know that $\sigma^{(h)}(X)\neq 0$. Then we can compute $\sigma^{(k-h)}(X)$ in the following way: since $\sigma^{(h)}(X)$ has at least a nonzero entry, there exists a word $w$ of length $h$ such that $\sigma(X)_w\neq 0$. For every word $v$ of length $k-h$ we want to determine $\sigma(X)_v$. The shuffle identity \cite[Section 4.1]{AFS19} implies that
\begin{align}\label{equation: shuffle identity}
\sigma(X)_v\cdot\sigma(X)_w=\sigma(X)_{v\shuffle w}\Rightarrow\sigma(X)_v=\frac{\sigma(X)_{v\shuffle w}}{\sigma(X)_w}.
\end{align}
Observe that $v\shuffle w$ is sum of length $k$ words, so we can compute $\sigma(X)_{v\shuffle w}$ as sum of entries of $\sigma^{(k)}(X)$. We can formalize this construction: if we define
\[\VV_{d,k,h}^\circ=\{(\sigma^{(k)}(X),\sigma^{(h)}(X))\mid X \mbox{ is a path in }\R^d\}\subseteq\U_{d,k}^\circ\times\U_{d,h}^\circ,\]
then there exists a rational map
\begin{equation}\label{eq: rational map from k-universal to k-h universal} 
\phi_{k,h}:\VV^\circ_{d,k,h} \dashrightarrow\U_{d,k-h}^\circ 
\end{equation}
sending $(\sigma^{(k)}(X),\sigma^{(h)}(X))$ to $\sigma^{(k-h)}(X)$, defined on pairs corresponding to paths $X$ such that $\sigma^{(h)}(X)\neq 0$.
\end{remark}

\subsection*{Acknowledgments}
The idea for this project arose during the conference Numerical (Nonlinear) Algebra in the Real World, held at MPI-CBG Dresden in 2025: FG and PS thank Heather A. Harrington for supporting their visit during that time. VG and PS benefited from research stays at the University of Warsaw. The authors thank Bernd Sturmfels for suggesting \Cref{remark: the loop variety is toric} and Felix Lotter for his help with the Macaulay2 package \texttt{PathSignatures}.

VG is member of the italian group INdAM-GNSAGA. FG acknowledges support by the National Science Center, Poland, under the project ``Tensor rank and its applications to signature tensors of paths'', 2023/51/D/ST1/02363. PS acknowledges support by the National Science Center, Poland, under the  project "MAGiCS", 2025/56/C/ST1/00274, and by the European Union under NextGenerationEU. PRIN 2022, Prot. 2022E2Z4AK and PRIN 2022 SC-CUP: I53C24002240006. 

\subsection*{AI disclosure} Generative AI was not used in the research or preparation of this manuscript.

\subsection*{Data availability statement} Data sharing is not applicable to this article as no new data were created or analyzed in this study.

\subsection*{Declaration of competing interests} No competing interest are reported by the authors.


\section{Naive persistence paths}
In this section we consider the naive persistence map of barcodes as defined in \cite{CNO2020}, and study the basic properties of the resulting paths. The results of this section are preliminary to the later study of the signature varieties of such class of paths. In particular, a crucial role will be played by the areas of the naive persistence paths, as they identify different connected components of the image of the naive persistence map.
\begin{definition}\label{definition: naif embedding}
Let $B=( [b_1,d_1), \ldots , [b_m,d_m) )
\in\BBar_m$. Let $b_0=\min\{b_1,\dots,b_m\}$ and $d_0=\max\{d_1,\dots,d_m\}$. The {\em naive persistence path} associated to $B$ is the path $\iota_N(B):[0,d_0-b_0]\to\R^m$ defined as
\[ \iota_N(B)(t) =(t \mathbb{1}_{[b_1-b_0,d_1-b_0]}(t),\dots,t \mathbb{1}_{[b_m-b_0,d_m-b_0]}(t) )= t \sum_{j =1}^m \mathbb{1}_{[b_j-b_0,d_j-b_0]}(t) e_j, \]
where $\mathbb{1}_{I}(t)$ is the function being $1$ over the interval $I$ and zero everywhere else.
\end{definition}

We start by recording basic properties of naive paths.
\begin{proposition}\label{proposition: properties of naive paths}
Let $B=([b_1,d_1), \ldots , [b_m,d_m))\in\BBar_m$ be a barcode. 
\begin{enumerate}

\item\label{item: naive invariant under translation} If $\lambda\in\R$ and $C=([b_1+\lambda,d_1+\lambda), \ldots , [b_m+\lambda,d_m+\lambda) )$, then $\iota_N(B)=\iota_N(C)$. 

\item\label{item: naive invariant under permutation} 
$\iota_N(B)$ is not invariant under permutation of the intervals of $B$. 

\item\label{item: naive nonnegative loop treelike} $\iota_N(B)$ takes values in $(\R_{\ge 0})^m$, is not a loop and contains no tree-like excursions.

\item\label{item: naive inverse and concatenation}
Naive persistence paths are not closed under inversion and concatenation of paths.

\item\label{item: naive piecewise linear and number of pieces} $\iota_N(B)$ is piecewise linear with at most $2m-1$ steps.

\end{enumerate} 
\begin{proof}
(\Cref{item: naive invariant under translation,item: naive invariant under permutation}) These properties are direct consequences of  \Cref{definition: naif embedding}. \\
(\Cref{item: naive nonnegative loop treelike}) Notice that $\iota_N(B)(0)=(0,\dots,0)$ and each entry of  $\iota_N(B)$ is non-decreasing with respect to $t$. This implies that $\iota_N(B)(d_0-b_0)\neq(0,\dots,0)=\iota_N(B)(0)$ because $B$ contains at least one nontrivial interval, so $\iota_N(B)$ is not a loop. The fact that the entries of $\iota_N(B)$ are non decreasing also implies that the path does not contain any tree-like excursion and that its image is contained in $(\R_{\ge 0})^m$.\\
(\Cref{item: naive inverse and concatenation}) By \Cref{definition: naif embedding} each coordinate of a naive persistence path is nondecreasing, hence the inverse path is not a naive persistence path. Moreover, we notice that once one of the coordinates stops increasing, it remains constant, hence the class of naive persistence paths is not closed under concatenation. \\
(\Cref{item: naive piecewise linear and number of pieces}) In order to prove that $\iota_N(B)$ is piecewise linear with at most $2m-1$ steps, we apply \Cref{item: naive invariant under translation} to assume, without loss of generality, that $\min\{b_1,\dots,b_m\}=0$. Consider the set $S=\{b_1,d_1,\dots,b_m,d_m\}$ of all starting and ending points of all intervals of $B$ and order it in a way that $S=\{s_1,\dots,s_{2m}\}$ with $0=s_1\le \dots\le s_{2m-1}\le s_{2m}=d_0-b_0$. For every $i\in\{2,\dots ,2m\}$, in the sub-interval $[s_{i-1},s_i]$, the characteristic functions $\mathbb{1}_{[b_m,d_m]}(t)$ appearing in \Cref{definition: naif embedding} are constant, either 0 or 1. Hence
\[\iota_N(B)_{|[s_{i-1},s_i]}(t)=t \sum_{j \in J} e_j\]
for some subset $J\subseteq \{1,\dots,m\}$. This means that $\iota_N(B)_{|[s_{i-1},s_i]}$ parametrizes a segment. Since $S$ has at most $2m$ elements, the number of these segments is at most $2m-1$.
\end{proof}
\end{proposition}
\begin{remark}\label{item: no gap} 
The naive persistence map does not read off gaps between the intervals in a barcode. More precisely, if a barcode $B$ can be written as $B=B_1\cup B_2$ such that the intervals of $B_i$ are all contained in an interval $[s_i,t_i]$ with $t_1 < s_2$, then $\iota_N(B) = \iota_N(B_1 \cup B_2')$ where $B_2'$ is obtained by translating the intervals of $B_2$ by $t_1-s_2$. For instance, if $b_1\leq d_1<b_2\leq d_2$, then $\iota_N(([b_1,d_1),[b_2,d_2))) = \iota_N(([b_1,d_1),[d_1,d_2-b_2+d_1)))$. 
For this reason, we will always assume that there is no gap between the intervals forming a barcode. 
\end{remark}

The signature map of naive persistence path is piecewise polynomial. Moreover, there are different subsets of $\Bbar_m$, which we will call \emph{patches}, such that the signature restricts to a polynomial map on each of these sets. \Cref{lemma:area formulas} will allow us to distinguish patches in $\Bbar_2$.

\begin{lemma}\label{lemma:area formulas}
Let $B=([b_1,d_1),[b_2,d_2))\in\BBar_2$ and let $a\in\R$ be the Lévy area of 
$\iota_N(B)$.
\begin{enumerate}
\item \label{item: area standaard-}If $b_1\le b_2\le d_1\le d_2$, then $a=-\frac12((d_1-b_1)(d_2-b_2)-(d_1-b_2)^2)\le 0$.
\item \label{item: area nested horiz}If $b_1\le b_2< d_2\le d_1$, then $a=\frac12(d_2-b_2)(b_{1}-b_{2}+d_{1}-d_{2})$.
\item  \label{item: area standaard+}If $b_2\le b_1\le d_2\le d_1$, then $a=\frac12((d_1-b_1)(d_2-b_2)-(d_2-b_1)^2)\ge 0$.
\item\label{item: area nested vert}If $b_2\le b_1< d_1\le d_2$, then  $a=\frac12 (d_1 - b_1) (b_1 - b_2 + d_1 - d_2)$.
\end{enumerate}
\begin{proof}
One can easily compute the areas by the iterated integral definition \eqref{defin di signature con gli iterated integrals}. However, we find more instructive to get the formulas by looking at the pictures of the paths.

\begin{enumerate}
    \item In this case the paths lies below the segment joining the endpoints, so $a\le 0$. \Cref{fig: case 1 lemma area formulas} shows the path corresponding to this case. We compute the absolute value of the area as the difference of two triangles, obtaining
\begin{align*}
-a&=\frac12(d_1-b_1)(d_2-b_2)-\frac12(d_1-b_2)^2.
\end{align*}We compute the absolute value of the area as the difference of two triangles, obtaining
\begin{align*}
-a&=\frac12(d_1-b_1)(d_2-b_2)-\frac12(d_1-b_2)^2.
\end{align*}
\item In this case the Lévy area may assume positive or negative sign. \Cref{fig: case 2 lemma area formulas} shows the corresponding path. The intersection point between the path and the dotted segment is 
\begin{align*}
(x,y)=\left(\frac{(d_1-b_1)(b_1-b_2)}{d_2-d_1-b_2+b_1},\frac{(b_1-b_2)(d_2-b_2)}{d_2-d_1-b_2+b_1}\right),
\end{align*}
hence the Lévy area, computed as difference of the two triangles, is
\begin{align*}
a &=\frac{d_1-d_2}{2}\left(d_2-b_2-\frac{(b_1-b_2)(d_2-b_2)}{d_2-d_1-b_2+b_1}\right)-\frac{b_2-b_1}{2}\frac{(b_1-b_2)(d_2-b_2)}{d_2-d_1-b_2+b_1} \\
& =\frac12(d_2-b_2)(b_{1}-b_{2}+d_{1}-d_{2}).
\end{align*}
\end{enumerate}
Case \eqref{item: area standaard+} is analogous to \eqref{item: area standaard-}, while case \eqref{item: area nested vert} is analogous to \eqref{item: area nested horiz}.
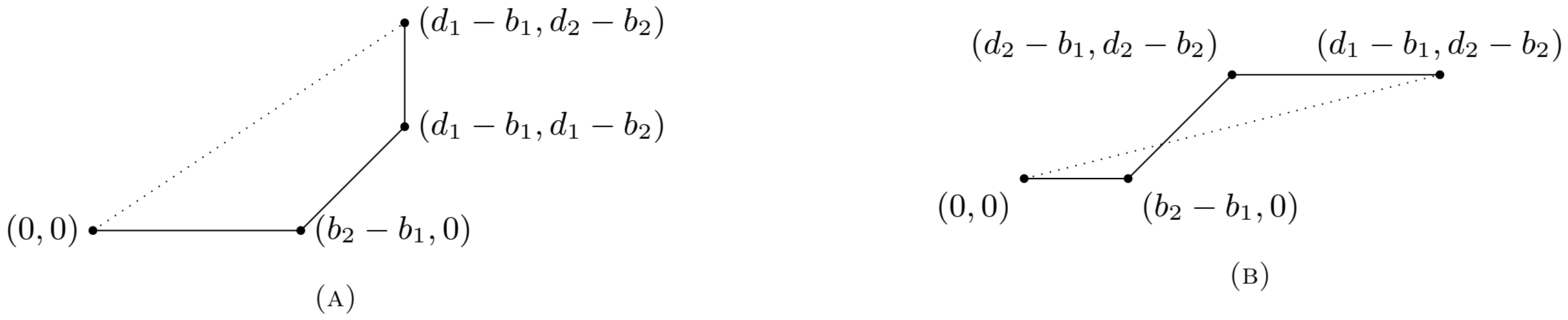
\begin{figure}[H]
    \begin{center}
        \begin{subfigure}[l]{0.45\linewidth}
            \centering
            \begin{tikzpicture}
            \draw (0, 0) -- (2, 0) --(3,1) -- (3,2);
            \draw[dotted] (0, 0) --(3,2);
            \filldraw (0,0) circle (1pt) node[anchor=east]{\small $(0,0)$};
            \filldraw (2,0) circle (1pt) node[anchor=west]{\small $(b_2-b_1,0)$};
            \filldraw (3,1) circle (1pt) node[anchor=west]{\small $(d_1-b_1,d_1-b_2)$};
            \filldraw (3,2) circle (1pt) node[anchor=west]{\small $(d_1-b_1,d_2-b_2)$}; 
            \end{tikzpicture}
            \caption{}
		      \label{fig: case 1 lemma area formulas}
        \end{subfigure}
        \hfill
	    \begin{subfigure}[r]{0.45\linewidth}
            \centering
            \begin{tikzpicture}
            \draw (0, 0) -- (1, 0) --(2,1) -- (4,1);
            \draw[dotted] (0, 0) --(4,1);
            \filldraw (0,0) circle (1pt) node[anchor=north east]{\small $(0,0)$};
            \filldraw (1,0) circle (1pt) node[anchor=north west]{\small $(b_2-b_1,0)$};
            \filldraw (2,1) circle (1pt) node[anchor=south east]{\small $(d_2-b_1,d_2-b_2)$};
            \filldraw (4,1) circle (1pt) node[anchor=south]{\small $(d_1-b_1,d_2-b_2)$};
            \end{tikzpicture} 
            \caption{}
		      \label{fig: case 2 lemma area formulas}
        \end{subfigure}
    \end{center}
    \caption{The path (A) corresponds to the case \eqref{item: area standaard-}, while the path (B) corresponds to to case \eqref{item: area nested horiz}.}
\end{figure}
\end{proof}
\end{lemma}

\begin{definition}\label{definition: standard and nested}
Barcodes of type \eqref{item: area standaard-} and \eqref{item: area standaard+} are called \emph{negative standard} and \emph{positive standard} barcodes, respectively
. Barcodes of type \eqref{item: area nested horiz} and \eqref{item: area nested vert} are called \emph{nested}
. We will call them the four \emph{patches} of $\Bbar_2$ for naive maps. A barcode which is both nested and standard is called \emph{degenerate}
.
\end{definition}

\begin{remark}\label{remark: nested e standard non possono avere la stessa area}
Observe that a standard path and a nested path with the same endpoint cannot have the same Lévy area. Indeed, the difference between the absolute value of the two Lévy areas, up to a factor 2, is
\begin{align*}
-(d_1-b_1)(d_2-b_2)+(d_1-b_2)^2-(d_2-b_2)(b_1-b_2+d_1-d_2)=(d_2-d_1)^2\ge 0,
\end{align*}
which is zero only in the degenerate case $d_2=d_1$
. 
In \Cref{fig:area standard} the Lévy area of the naive path of a degenerate barcode (in black) is the area of the triangle $ABE$, while the area of a path coming from a standard barcode is the quadrilateral $ACDE$, which contains $ABE$. 
On the other hand,  in \Cref{fig:area nested} the Lévy area of the naive path of a nested barcode is the difference of the areas of the triangles $AFG$ and $EHG$, so it is smaller that the area of the triangle $AFG$, which is contained in $ABE$. 
\begin{figure}[H]
    \begin{center}
        \begin{subfigure}[l]{0.45\linewidth}
            \centering
            \begin{tikzpicture}[scale=0.5]
                \draw[thick] (0, 0) -- (0,2) --(3,5);
                \filldraw (0,0) circle (2pt) node[anchor=east]{$A$};
                \filldraw (0,2) circle (2pt) node[anchor=east]{$B$};
                \filldraw (0,4) circle (2pt) node[anchor=east]{$C$};
                \filldraw (1,5) circle (2pt) node[anchor=south]{$D$};
                \filldraw (3,5) circle (2pt) node[anchor=south]{$E$};
                \draw[thick, green] (0, 0) -- (0,4) --(1,5)--(3,5);
                \draw[dotted] (0, 0)  --(3,5);
            \end{tikzpicture}
            \caption{Path (green) of positive standard barcode}
		      \label{fig:area standard}
        \end{subfigure}
        \hfill
	    \begin{subfigure}[r]{0.45\linewidth}
            \centering
            \begin{tikzpicture}[scale=0.5]
                \draw[thick] (0, 0) -- (0,2) --(3,5);
                \filldraw (0,0) circle (2pt) node[anchor=east]{$A$};
                \filldraw (0,2) circle (2pt) node[anchor=south]{$B$};
                \filldraw (0.02,1.5) circle (2pt) node[anchor=east]{$F$};
                \filldraw (3,4.5) circle (2pt) node[anchor=west]{$H$};
                \filldraw (2.25,3.75) circle (2pt) node[anchor=north]{$G$};
                \filldraw (3,5) circle (2pt) node[anchor=south]{$E$};
                \draw[dotted] (0, 0)  --(3,5);
                \draw[thick, red] (0.02, 0) -- (0.02,1.5) --(3,4.5)--(3,5);
            \end{tikzpicture}
            \caption{Path (red) of nested barcode of type \eqref{item: area nested vert}}
		      \label{fig:area nested}
        \end{subfigure}
    \end{center}
    \caption{}
\end{figure}
\end{remark}

We conclude the section by observing that the coordinate projection of a naive path is still a naive path. It will allow us to work by induction on $m$ and will be the key to \Cref{algo:recover m-barcode from naive matrix}. 

\begin{remark}\label{remark: 2-barcode as projection of m-barcode}
Let $B=([b_1,d_1), \ldots , [b_m,d_m))\in\BBar_m$ and let $X=\iota_N(B):[0,1]\to\RR^m$. Given $h$ distinct indices  $i_1,\dots,i_h\in \{ 1,\dots,m\}$, denote by $\pi:\RR^m \rightarrow \RR^h$ the projection onto the coordinates $i_1,\dots,i_h$. If we call $Y=\pi\circ X:[0,1]\to\R^h$ and $C=\{ [b_{i_1},d_{i_1}), \ldots , [b_{i_h},d_{i_h}) \}\in\BBar_h$, then
\begin{align*}
Y(t)=\pi(X(t))=\pi\left(t \sum_{j =1}^m \mathbb{1}_{[b_j,d_j]}(t) e_j \right)=t \sum_{r=1}^h \mathbb{1}_{[b_{i_r},d_{i_r}]}(t) e_{i_r} =\iota_N(C)(t).
\end{align*}
In particular $\sigma^{(2)}(Y)$ is the $h\times h$ submatrix of $\sigma^{(2)}(X)$ consisting of its rows and columns corresponding to $i_1,\dots,i_h$.
\end{remark}

\section{Signature matrices of naive persistence paths}

In this section we consider the variety of $k$-th signature tensors of naive persistence paths, and we focus on the case of signature matrices
. In particular, we show that the second signature map is injective up to translation of the barcodes, and propose an algorithm to recover a barcode from its naive signature matrix. The algorithm will also lead us to find some equations of the variety of naive signature matrices. 
\begin{definition}\label{definition: naive signature variety}
Let $m$ and $k$ be positive integers. We define
\[
\NN^\circ_{m,k}=\{\sigma^{(k)}(\iota_N(B))\mid B\in\Bbar_m\}\subseteq(\R^m)^{\ot k}.
\]
The \emph{naive signature variety} $\NN_{m,k}$ is the Zariski closure of $\NN^\circ_{m,k}$ in $(\R^m)^{\ot k}$.
\end{definition}

\begin{remark}\label{remark: naive variety is affine cone}
Fix $k\in \N$. Let $B=( [b_1,d_1), \ldots , [b_m,d_m) )
\in\BBar_m$ and let $\alpha\in \RR_{\geq 0}$. If $C=( [\sqrt[k]{\alpha}\cdot b_1,\sqrt[k]{\alpha}\cdot d_1), \ldots , [\sqrt[k]{\alpha}\cdot b_m,\sqrt[k]{\alpha}\cdot d_m) )$ then $\sigma^{(k)}(\iota_N(C))=\alpha\cdot \sigma^{(k)}(\iota_N(B))$ by the Chen identity \eqref{eq: weak naif bound on the rank of a pw linear path}. In particular, $\NN_{m,k}$ is an affine cone and therefore its ideal is homogeneous.
\end{remark}

In this section we study in detail the case $m=k=2$. In \Cref{section: the naive signature variety} we will extend the results to higher values of $m$ and $k$. Let us consider one of the most interesting features of a signature map: injectivity.

\begin{proposition}\label{proposition: m=2 k=2 naive injectivity}\label{example: naive embedding m=2} Let $A,B\in\BBar_2$ be two barcodes. If $\sigma^{(2)}(\iota_N(A))=\sigma^{(2)}(\iota_N(B))$, then $A$ and $B$ are the same barcode up to translation.
\begin{proof}
By \Cref{proposition: properties of naive paths}\eqref{item: naive invariant under translation} it is not restrictive to assume that $A=([0,c_1),[a_2,c_2))$ and $B=([0,d_1),[b_2,d_2))$. Since $\sigma^{(2)}(\iota_N(A))$ and $\sigma^{(2)}(\iota_N(B))$ coincide, they have the same symmetric part, hence  $\sigma^{(1)}(\iota_N(A))^{\ot 2}=\sigma^{(1)}(\iota_N(B))^{\ot 2}$. By \Cref{proposition: properties of naive paths}\eqref{item: naive nonnegative loop treelike} we know that both $\sigma^{(1)}(\iota_N(A))$ and  $\sigma^{(1)}(\iota_N(B))$ have non-negative entries, so we conclude that $\sigma^{(1)}(\iota_N(A))=\sigma^{(1)}(\iota_N(B))$. Since both paths start from the origin, $\iota_N(A)$ and $\iota_N(B)$ have the same starting and ending point, hence $c_1=d_1$ and $c_2-a_2=d_2-b_2$. Moreover $\sigma^{(2)}(\iota_N(A))=\sigma^{(2)}(\iota_N(B))$ implies that $\iota_N(A)$ and $\iota_N(B)$ have the same Lévy area (see \cite[Section 5.1]{DE-FT2020}). We want to show that this implies that $A=B$. From \Cref{remark: nested e standard non possono avere la stessa area} we know that a standard path and a nested path with the same endpoints cannot have the same area, so $A$ and $B$ are either both standard or both nested. Let us distinguish the two cases.
\begin{itemize}
\item Suppose that $A$ and $B$ are both standard. Since $\iota_N(A)$ and $\iota_N(B)$ have the same Lévy area \Cref{lemma:area formulas} tells us that $d_1(d_2-b_2)-(d_1-b_2)^2=c_1(c_2-a_2)-(c_1-a_2)^2$. Combining this equation with $c_1=d_1$ and $c_2-a_2=d_2-b_2$ and recalling \Cref{item: no gap}, we get $a_2=b_2$ and $c_2=d_2$, that is, $A=B$. 
\item Suppose that $A$ and $B$ are both nested. Again by \Cref{lemma:area formulas}
\[(d_2-b_2)(b_1-b_2+d_1-d_2)=(c_2-a_2)(a_1-a_2+c_1-c_2).\]
Since $b_1=a_1=0$,  $c_2-a_2=d_2-b_2$ and $c_1=d_1$, we can simplify and get
\[b_1-b_2+d_1-d_2=a_1-a_2+c_1-c_2\Rightarrow b_2+d_2=a_2+c_2.\]
Together with $c_2-a_2=d_2-b_2$, this implies that $a_2=b_2$ and $c_2=d_2$, so $A=B$.\qedhere
\end{itemize}
\end{proof}
\end{proposition}

Thanks to \Cref{proposition: m=2 k=2 naive injectivity} we will be able to give a precise description of the semi-algebraic set $\NN_{2,2}^\circ$. 
According to \Cref{remark: nested e standard non possono avere la stessa area}, we can distinguish between nested and standard barcodes by just comparing their Lévy area to the Lévy area of a degenerate path, so the next step is to compute it.

\begin{lemma}\label{lemma: area del degenere}
Let $B=([b_1,d_1),[b_2,d_2))\in\BBar_2$. Let
\[\sigma^{(2)}(\iota_N(B))=\begin{pmatrix}s_{1,1}&s_{1,2}\\s_{1,2}&s_{2,2}
\end{pmatrix}+\begin{pmatrix}0&a\\-a&0
\end{pmatrix}
\]
be the decomposition of its signature matrix as sum of symmetric and skew-symmetric part. If $B$ is degenerate, then $|a|=\sqrt{s_{1,1}s_{2,2}}-\min\{s_{1,1},s_{2,2}\}$.
\begin{proof}
There are four kinds of degenerate path. We compute their Lévy areas according to \Cref{lemma:area formulas}. Since $\sigma^{(1)}(\iota_N(B))=\iota_N(B)(1)=(d_1-b_1,d_2-b_2)\in (\R_{\ge 0})^2$ and $\sigma^{(1)}(\iota_N(B))^{\ot 2}=\begin{pmatrix}s_{1,1}&s_{1,2}\\s_{1,2}&s_{2,2}
\end{pmatrix}$, we obtain $d_1-b_1=\sqrt{2s_{1,1}}$ and $d_2-b_2=\sqrt{2s_{2,2}}$.
\begin{enumerate}
\item If $b_1\le b_2\le d_1= d_2$, then $d_1-b_1\ge d_2-b_2$. This means that $s_{1,1}\ge s_{2,2}$ and so
\begin{align*}
a&=-\frac12((d_1-b_1)(d_1-b_2)-(d_1-b_2)^2)=-\frac12(\sqrt{2s_{1,1}}\sqrt{2s_{2,2}}-2s_{2,2})\\&=-\sqrt{s_{1,1}}\sqrt{s_{2,2}}+s_{2,2}=-\sqrt{s_{1,1}s_{2,2}}+\min\{s_{1,1},s_{2,2}\}.
\end{align*}
\item If $b_1= b_2\le d_2\le d_1$, then $d_1-b_1\ge d_2-b_2$. This means that $s_{1,1}\ge s_{2,2}$ and so \begin{align*}
a&=\frac12(d_2-b_2)(d_{1}-d_{2})=\frac12\sqrt{2s_{2,2}}(\sqrt{2s_{1,1}}-\sqrt{2s_{2,2}})\\
&=\sqrt{s_{2,2}s_{1,1}}-s_{2,2}=\sqrt{s_{2,2}s_{1,1}}-\min\{s_{1,1},s_{2,2}\}.
\end{align*}
\item If $b_2\le b_1\le d_2= d_1$, then $d_1-b_1\le d_2-b_2$. This means that $s_{1,1}\le s_{2,2}$ and so  \begin{align*}
a&=\frac12((d_1-b_1)(d_1-b_2)-(d_1-b_1)^2)=\frac12(\sqrt{2s_{1,1}}\sqrt{2s_{2,2}}-2s_{1,1})\\
&=\sqrt{s_{1,1}s_{2,2}}-s_{1,1}=\sqrt{s_{1,1}s_{2,2}}-\min\{s_{1,1},s_{2,2}\}.
\end{align*}
\item If $b_2= b_1\le d_1\le d_2$, then $d_1-b_1\le d_2-b_2$. This means that $s_{1,1}\le s_{2,2}$ and so \begin{align*}a&=\frac12 (d_1 - b_1) ( d_1 - d_2)=\frac12 \sqrt{2s_{1,1}} (\sqrt{2s_{1,1}}-\sqrt{2s_{2,2}})
\\&=s_{1,1}-\sqrt{s_{2,2}s_{1,1}}=-\sqrt{s_{2,2}s_{1,1}}+\min\{s_{1,1},s_{2,2}\}.
\qedhere\end{align*}
\end{enumerate}
\end{proof}
\end{lemma}
We are now ready to give our description of $\NN_{2,2}^\circ$.

\begin{proposition}\label{lemma: 2 barcode recovery from sigma 2}
Let $M\in \R^{2\times 2}$. Denote by $$S=\begin{pmatrix} s_{1,1}&s_{1,2}\\s_{1,2}&s_{2,2}
\end{pmatrix}\mbox{and }A=\begin{pmatrix}0&a\\-a&0
\end{pmatrix}$$ its symmetric and skew-symmetric part. Set 
\[
s=\min\{s_{1,1},s_{2,2}\}.
\]
Then $M$ is the second signature of a 2-barcode naive path if and only if 
$s\ge 0$,  $\rk (S)\le 1$,  
and one of the following additional sets of conditions holds:
\begin{enumerate}
\item\label{item: condition standard+} $\sqrt{s_{1,1}s_{2,2}}-s\le a\le \sqrt{s_{1,1}s_{2,2}}$, in which case $M$ is the second signature of the naive path of a standard positive barcode.
\item \label{item: condition nested+}
$0\le |a| \le \sqrt{s_{1,1}s_{2,2}}-s$, in which case $M$ is the second signature of the naive path of a nested barcode.
\item \label{item: condition standard-}
$-\sqrt{s_{1,1}s_{2,2}}\le a\le -\sqrt{s_{1,1}s_{2,2}}+s$, in which case $M$ is the second signature of the naive path of a standard negative barcode. 
\end{enumerate}
\begin{proof} Assume that there exists $B\in\BBar_2$ such that $M=\sigma^{(2)}(\iota_N(B))$. By \cite[Section 2.1]{AFS19} the symmetric matrix $S=\frac{1}{2}\sigma^{(1)}(\iota_N(B))\ot\sigma^{(1)}(\iota_N(B))$ has rank one and its diagonal entries $s_{1,1}$ and $s_{2,2}$ are squares, hence non-negative. Moreover, the subset of the plane enclosed by a positive standard naive persistence path is a subset of the right-angled triangle of vertices $(0,0)$, $(d_1-b_1, 0)$, $(d_1-b_1, d_2-b_2)$, whose area is
\[
\frac12(d_1-b_1)(d_2-b_2)=\frac12\sqrt{2s_{1,1}}\sqrt{2s_{2,2}}=\sqrt{s_{1,1}s_{2,2}}.
\]
On the other hand, \Cref{remark: nested e standard non possono avere la stessa area} implies that its Lévy area $a$ is greater or equal than the Lévy area of the degenerate path, which is $\sqrt{s_{1,1}s_{2,2}}$ by \Cref{lemma: area del degenere}. That is case \eqref{item: condition standard+}. Case \eqref{item: condition standard-} is the analogous for negative standard naive persistence paths. The remaining paths are nested.

Conversely, take a matrix $M$ satisfying $s_{1,1},s_{2,2}\geq 0$ and $\rk (S)\le 1$
. We want to define a barcode $B=([b_1,d_1),[b_2,d_2))$ such that $M=\sigma^{(2)}(\iota_N(B))$.
\begin{enumerate}
\item Assume that \eqref{item: condition standard+} holds. According to \Cref{lemma: area del degenere}, this means that the path we are looking for has positive Lévy area, larger than the area of the degenerate path, so our $B$ will be a standard positive barcode. Thanks to \Cref{proposition: properties of naive paths}\eqref{item: naive invariant under translation} we assume, without loss of generality, that $b_2=0$. Then $\sigma^{(1)}(\iota_N(B))=(d_1-b_1,d_2)$, so
\[
\begin{pmatrix}
s_{1,1} &s_{1,2}\\s_{1,2} & s_{2,2}
\end{pmatrix}
=\frac12\sigma^{(1)}(\iota_N(B))^{\ot 2}=\frac12(d_1-b_1,d_2)^{\ot 2}=\frac12\begin{pmatrix}
(d_1-b_1)^2 &(d_1-b_1)d_2\\(d_1-b_1)d_2 & d_2^2
\end{pmatrix}.
\]
This gives us two conditions $(d_1-b_1)^2=2s_{1,1}$ and $d_2^2=2s_{2,2}$. In addition, \Cref{lemma:area formulas} also tells us that a standard positive barcode satisfies $a=\frac12(d_2(d_1-b_1)-(d_2-b_1)^2)$. Hence we have to define the barcode $B$ in such a way that
\[\begin{cases}
2s_{1,1}=(d_1-b_1)^2\\
2s_{2,2}=d_2^2\\
2a=d_2(d_1-b_1)-(d_2-b_1)^2.
\end{cases}\]
By \Cref{proposition: properties of naive paths} the endpoint $
(d_1-b_1,d_2)
$ has non-negative entries, so
\[\begin{cases}
\sqrt{2s_{1,1}}=d_1-b_1\\
\sqrt{2s_{2,2}}=d_2\\
2a=d_2(d_1-b_1)-(d_2-b_1)^2
\end{cases}\Rightarrow\begin{cases}
\sqrt{2s_{1,1}}=d_1-b_1\\
\sqrt{2s_{2,2}}=d_2\\
2a=\sqrt{2s_{2,2}}\sqrt{2s_{1,1}}-(\sqrt{2s_{2,2}}-b_1)^2.
\end{cases}\]
The last equation becomes $b_1^2-2\sqrt{2s_{2,2}}b_1+2s_{2,2}-2\sqrt{s_{1,1}s_{2,2}}+2a=0$. Under assumption \eqref{item: condition standard+} the discriminant
\[
\frac{\Delta}{4}=2s_{2,2}-2s_{2,2}+2\sqrt{s_{1,1}s_{2,2}}-2a=2(\sqrt{s_{1,1}s_{2,2}}-a)
\]
is non-negative, so we have two solutions $$b_1=\sqrt{2s_{2,2}}\pm\sqrt{2(\sqrt{s_{2,2}s_{1,1}}-a)}=\sqrt{2}\left(\sqrt{s_{2,2}}\pm\sqrt{\sqrt{s_{1,1}s_{2,2}}-a}\right).$$
Since $b_1\le d_1=\sqrt{2s_{2,2}}$, the only possibility is $b_1=\sqrt{2}(\sqrt{s_{2,2}}-\sqrt{\sqrt{s_{1,1}s_{2,2}}-a})$, 
from which we recover the whole barcode
\begin{align}\label{equation: ricostruzione barcode 1}
b_1&=\sqrt{2}(\sqrt{s_{2,2}}-\sqrt{\sqrt{s_{1,1}s_{2,2}}-a}) \nonumber \\
d_1&=\sqrt{2}(\sqrt{s_{1,1}}+\sqrt{s_{2,2}}-\sqrt{\sqrt{s_{1,1}s_{2,2}}-a}) \\
d_2&=\sqrt{2s_{2,2}}.\nonumber
\end{align}
\item Assume that condition \eqref{item: condition nested+} holds. If $a \geq 0$, then the Lévy area is positive, but smaller in absolute value than the area of the degenerate path. In particular, we want $B$ to be a nested barcode with non-negative Lévy area. Without loss of generality we assume that $s_{1,1}\ge s_{2,2}$, that is $s=s_{2,2}$. By \Cref{proposition: properties of naive paths}\eqref{item: naive invariant under translation} we can assume $b_1=0$ (respectively $b_2=0$). Now we consider the case $a\geq 0$.  \Cref{lemma:area formulas} gives 
\[\begin{cases}
\sqrt{2s_{1,1}}=d_1\\
\sqrt{2s_{2,2}}=d_2-b_2\\
2a=(d_2-b_2)(d_1-d_2-b_2)
\end{cases}\Rightarrow 2a=\sqrt{2s_{2,2}}(\sqrt{2s_{1,1}}-(\sqrt{2s_{2,2}}+b_2)-b_2).\]
We obtain $a=\sqrt{s_{2,2}s_{1,1}}-s_{2,2}-\sqrt{2s_{2,2}}b_2$, hence we get the barcode with
\begin{align}\label{equation: ricostruzione barcode 2}
d_1&=\sqrt{2s_{1,1}} \nonumber \\
b_2&=\frac{\sqrt{s_{2,2}s_{1,1}}-s_{2,2}-a}{\sqrt{2s_{2,2}}}\\
d_2&=\sqrt{2s_{2,2}}+\frac{\sqrt{s_{2,2}s_{1,1}}-s_{2,2}-a}{\sqrt{2s_{2,2}}}. \nonumber 
\end{align}
Notice that hypothesis \eqref{item: condition nested+} guarantees that $b_2\ge 0$, so the barcode is actually nested. The case $a\leq 0$ is analogous with negative Lévy area, and again for $s_{11}\geq s_{22}$ one gets $a=\sqrt{2s_{1,1}}b_1+s_{1,1}-\sqrt{s_{1,1}s_{2,2}}$. The cases with $s_{2,2}\ge s_{1,1}$ are similar with $b_2=0$.
\item According to \Cref{lemma: area del degenere}, condition \eqref{item: condition standard-} says that the Lévy area of $\iota_N(B)$ is negative, but in absolute value it is larger than the area of the degenerate path, so we want our $B$ to be a standard negative barcode. \Cref{proposition: properties of naive paths}\eqref{item: naive invariant under translation} allows us to assume that $b_1=0$. By considering the area formula from \Cref{lemma:area formulas}, we get the three equations
\[
\begin{cases}
\sqrt{2s_{1,1}}=d_1\\
\sqrt{2s_{2,2}}=d_2-b_2\\
-2a=d_1(d_2-b_2)-(d_1-b_2)^2
\end{cases}\Rightarrow\begin{cases}
\sqrt{2s_{1,1}}=d_1\\
\sqrt{2s_{2,2}}=d_2-b_2\\
-2a=\sqrt{2s_{1,1}}\sqrt{2s_{2,2}}-(\sqrt{2s_{1,1}}-b_2)^2.
\end{cases}
\]
The last equation becomes $b_2^2-2\sqrt{2s_{1,1}}b_2+2s_{1,1}-2\sqrt{s_{1,1}s_{2,2}}-2a=0$. Under assumption \eqref{item: condition standard-} the discriminant
\[
\frac{\Delta}{4}=2s_{1,1}-2s_{1,1}+2\sqrt{s_{1,1}s_{2,2}}+2a=2(\sqrt{s_{1,1}s_{2,2}}+a)
\]
is non-negative, so we have two solutions $$b_2=\sqrt{2s_{1,1}}\pm\sqrt{2(\sqrt{s_{2,2}s_{1,1}}+a)}=\sqrt{2}\left(\sqrt{s_{1,1}}\pm\sqrt{\sqrt{s_{1,1}s_{2,2}}+a}\right).$$
As in the previous case, only one solution makes sense. Indeed our construction requires $b_1\le d_1=\sqrt{2s_{1,1}}$, so we recover uniquely the standard negative barcode
\begin{align}\label{equation: ricostruzione barcode 4}
d_1&=\sqrt{2s_{1,1}}\nonumber\\
b_2&=\sqrt{2}(\sqrt{s_{1,1}}-\sqrt{\sqrt{s_{1,1}s_{2,2}}+a})\\
d_2&=\sqrt{2s_{2,2}}+\sqrt{2}(\sqrt{s_{1,1}}-\sqrt{\sqrt{s_{1,1}s_{2,2}}+a}).\nonumber\qedhere
\end{align}
\end{enumerate}\end{proof}
\end{proposition}

The proof of  \Cref{lemma: 2 barcode recovery from sigma 2} is constructive: given $M\in\R^{2\times 2}$ satisfying the hypothesis of \Cref{lemma: 2 barcode recovery from sigma 2}, formulas \eqref{equation: ricostruzione barcode 1}, \eqref{equation: ricostruzione barcode 2}  and \eqref{equation: ricostruzione barcode 4} allow us to explicitly recover a barcode $B$ such that $\sigma^{(2)}(\iota_N(B))=M$. Such $B$ is unique up to translation. We generalize this argument to any $m\ge 2$: given an $m\times m$ matrix $M$, the following algorithm, based on \Cref{remark: 2-barcode as projection of m-barcode}, determines whether there exists $B\in\Bbar_m$ such that $\sigma^{(2)}(\iota_N(B))=M$. If this is the case, the algorithm explicitly constructs one such barcode.

\begin{algorithm}[H]
\caption{Recovery of a barcode from its naive signature matrix.}
\flushleft{
\textbf{Input:} An $m\times m$ matrix $M$.}
\flushleft{
\textbf{Output:}
If $M\notin\NN_{m,2}^\circ$, then return \textquotedblleft$M$ is not a naive signature matrix." Otherwise return a barcode $B\in\Bbar_m$ such that $M=\sigma^{(2)}(\iota_N(B))$.
}
\flushleft{
\textbf{Procedure:}
}
\begin{enumerate}[label={Step \arabic*}.]
\noindent\hspace{-1cm} Let $M_{[i,j]}$ be the $2\times 2$ submatrix of $M$ given by columns and rows $i,j$. 
\item\label{algobis: step 2} If $\rk(M+M^T)\le 1$, then set $k=1$ and go to \ref{algobis: step 3}. Otherwise
\textbf{return} \textquotedblleft$M$ is not a naive signature matrix".
\item \label{algobis: step 3} 
For every $l\in\{k+1,\dots,m\}$, apply \Cref{lemma: 2 barcode recovery from sigma 2} to check if $M_{[k,l]}\in\NN_{2,2}^\circ$. If for every $l$ there exists a barcode  whose naive signature matrix is $M_{[k,l]}$, then define $(I_k(k,l),I_l(k,l))$ to be one such barcode where 0 is the startpoint of $I_k(k,l)$ and go to \ref{algobis: step 4}. Otherwise \textbf{return} \textquotedblleft$M$ is not a naive signature matrix".
\item \label{algobis: step 4} If $k=1$, then go to \ref{algobis: step 6}. If $k\ge 2$, then for every $l\in\{k+1,\dots,m\}$, translate the barcode $(I_k(k,l),I_l(k,l))$ in such a way that $I_k(k,l)$ coincides with $I_k(1,k)$.
\item \label{algobis: step 5} After the translation, if $I_l(k,l)=I_l(1,l)$ for every $l\in\{k+1,\dots,m\}$, then go to \ref{algobis: step 6}. Otherwise \textbf{return} \textquotedblleft$M$ is not a naive signature matrix".
\item \label{algobis: step 6} Increase $k$ by 1. If $k<m$, then go to \ref{algobis: step 3}. Otherwise \textbf{return} \textquotedblleft$M$ is the signature matrix of the naive path of the barcode $(I_1(1,2),I_2(1,2),\dots,I_m(1,m))$".
\end{enumerate}
\label{algo:recover m-barcode from naive matrix}\end{algorithm}

We remark that \ref{algobis: step 2} is a necessary condition for the algorithm. For instance, the symmetric part of the matrix $$
M=\begin{bmatrix}
    4(3-2\sqrt{2}) & 4 & 1\\
    4 & \frac{4}{3-2\sqrt{2}}& -\frac{1}{3-2\sqrt{2}}\\
    1 &  -\frac{1}{3-2\sqrt{2}} &  \frac{1}{3-2\sqrt{2}}
\end{bmatrix}+\begin{bmatrix}
0 &-4 &-1 \\
4 & 0& -\frac{1}{3-2\sqrt{2}}  \\
1& \frac{1}{3-2\sqrt{2}} & 0
 \end{bmatrix}
$$ has rank greater than 1. However, each of the submatrices $M_{[1,2]},M_{[1,3]},M_{[2,3]}$  has symmetric part of rank 1 and satisfies \Cref{lemma: 2 barcode recovery from sigma 2}
. We give now an explicit example to illustrate how the algorithm works for $m=3$.

\begin{example}\label{example: algoritmo naive barcode recovery nel caso 3x3 } 
Let 
$$
M=\begin{bmatrix}
    a_1\\a_2\\a_3
\end{bmatrix}\begin{bmatrix}
    a_1&a_2&a_3
\end{bmatrix}+\begin{bmatrix}
    0 &\alpha & \beta\\
    -\alpha & 0 &\gamma \\
    -\beta & -\gamma & 0
\end{bmatrix}\in \R^{3\times 3}
$$
be a matrix whose symmetric part has rank 1. 
Assume that $M_{[1,2]}$ satisfies condition \eqref{item: condition nested+} of \Cref{lemma: 2 barcode recovery from sigma 2} 
while $M_{[1,3]},M_{[2,3]}$ both satisfy condition \eqref{item: condition standard-}
. Starting with $k=1$ we apply \ref{algobis: step 3} to the pairs $(1,2), (1,3)$. From $M_{[1,2]}$ we recover
\begin{align*}I_1(1,2)=(0,\sqrt{2}a_1)\mbox{ and }
I_2(1,2)=\left(\frac{a_1a_2-a_2^2-\alpha}{\sqrt{2}a_2},\frac{a_1a_2-a_2^2-\alpha}{\sqrt{2}a_2}+\sqrt{2}a_2\right)
\end{align*}
and from $M_{[1,3]}$ we recover
\begin{align*}I_1(1,3)=(0,\sqrt{2}a_1) \mbox{ and }
I_3(1,3)=(\sqrt{2}(a_1-\sqrt{a_1a_3+\beta}),\sqrt{2}(a_1-\sqrt{a_1a_3+\beta})+\sqrt{2}a_3).
\end{align*}Notice that by construction $I_1(1,2)$ e $I_1(1,3)$ start at zero and coincide. Since $k=1$ \ref{algobis: step 4} does not apply at this stage. Our candidate 3-barcode is $(I_1(1,2),I_2(1,2),I_3(1,3))$. Next, we increase $k$ to 2 (\ref{algobis: step 6}) and consider the remaining pair $(2,3)$ in \ref{algobis: step 3}. From $M_{[2,3]}$ we recover 
\begin{align*}
I_2(2,3)=( 0,\sqrt{2}a_2) \mbox{ and }
I_3(2,3)=(\sqrt{2}(a_2-\sqrt{a_2a_3+\gamma}), \sqrt{2}(a_2-\sqrt{a_2a_3+\gamma})+\sqrt{2}a_3 ).
\end{align*} Since $k=2$, \ref{algobis: step 4} now applies: we translate $(I_2(2,3),I_3(2,3))$ so that $I_2(2,3) $ coincides with $I_2(1,2)$. Concretely, we need to translate $I_2(2,3)$ by
 $$
   \lambda= \frac{a_1a_2-a_2^2-\alpha}{\sqrt{2}a_2}.
   $$
After this translation, \ref{algobis: step 5} requires us to check that the translated $I_3(2,3)$ coincides with $I_3(1,3)$. Since their lengths are equal, this reduces to matching their starting points, which gives 
$
\sqrt{2}(a_2-\sqrt{a_2a_3+\gamma})+\lambda=\sqrt{2}(a_1-\sqrt{a_1a_3+\beta})$.
This becomes
\begin{align}\label{equation: compatibility ex 3x3}
a_2^2-a_1a_2-\alpha=2a_2\sqrt{a_2a_3+\gamma}-2a_2\sqrt{a_1a_3+\beta}.
\end{align}
If this equation holds, the algorithm terminates and returns the desired 3-barcode. Otherwise, $M$ is not the signature matrix of a naive persistence path. 
\end{example}

In the following we show how to use  \Cref{algo:recover m-barcode from naive matrix} to compute some equations defining $\mathcal{N}_{m,2}$ as a subset of the universal variety $\mathcal{U}_{m,2}$. 

\begin{example}\label{example:quartic}
Continuing \Cref{example: algoritmo naive barcode recovery nel caso 3x3 }, we square \eqref{equation: compatibility ex 3x3} twice to resolve all square roots and we find the polynomial relation 
\begin{align*}
((a_2^2-a_1a_2-\alpha)^2-4a_2^2(a_2a_3+\gamma)-4a_2^2(a_1a_3+\beta))^2=64a_2^4(a_1a_3+\beta)(a_2a_3+\gamma).
\end{align*}
In the notation of \Cref{example: algoritmo naive barcode recovery nel caso 3x3 }, we substitute
\[
a_1a_2 + \alpha = t_{1,2}, \quad a_1a_3 + \beta = t_{1,3}, \quad a_2a_3 + \gamma = t_{2,3}, \quad a_i^2=t_{i,i} 
\]
and we obtain $64t_{2,2}^2t_{1,3}t_{2,3}=
((t_{2,2}-t_{1,2})^2-4t_{2,2}t_{2,3}-4t_{2,2}t_{1,3})^2$. This polynomial vanishes on one of the irreducible components of $\NN_{3,2}$, namely on the image of the patch \[\{([0,d_1),[b_2,d_2),[b_3,d_3))\in\BBar_3\mid 0\leq b_2\leq b_3\leq d_2\leq d_1\leq d_3\}.
\]
In 
\Cref{example: eq in piu universale} we check that such quartic, together with the six quadratic equations of $\mathcal{U}_{3,2}$ \cite[Table 1]{AFS19}, actually generates the ideal of such irreducible component.

\end{example}

We conclude this section with one last result on the equations of $\mathcal{N}_{m,2}$: if two intervals are disjoint, then some entry of the signature matrix vanishes.

\begin{proposition}\label{prop:linear sections}
Let $B=(I_1,\ldots, I_m)\in \BBar_m$ and let $M=\sigma^{(2)}(\iota_N(B))
$. Let $1\le h < k\le m$.
\begin{enumerate}
\item\label{prop:linear sections negative area} $M_{h,k}=0$ if and only if $I_h \cap I_k =\emptyset$ and $(I_h,I_k)$ is a negative standard barcode.
\item $M_{k,h}=0$ if and only if $I_h \cap I_k =\emptyset$ and $(I_h,I_k)$ is a positive standard barcode.
\end{enumerate}
\end{proposition}

\begin{proof}
Let $S$ and $A$ be the symmetric and skewsymmetric part of $M$. We prove the first statement, the second one is analogous. 
From \Cref{remark: 2-barcode as projection of m-barcode} we know that $S_{h,k}=\frac{1}{2}(d_k-b_k)(d_h-b_h)$ and $A_{h,k}$ is the area of the naive path corresponding to the $2$-barcode $(I_h,I_k)$.

If $M_{h,k}=0$, then $-A_{h,k}=S_{h,k}$. In particular, the area of the path is negative and coincides with the area of a right-angled triangle. Therefore, from \Cref{remark: nested e standard non possono avere la stessa area} $(I_h,I_k)$ has to be a negative standard barcode with no diagonal segment in the path, that is $I_h\cap I_k= \emptyset$.
Second, the condition $I_h \cap I_k=\emptyset$ is equivalent to $|A_{h,k}|=\frac{1}{2}(d_h-b_h)(d_k-b_k)$, since the naive path of such $(I_h, I_k)$ is the concatenation of two axis segments. 
\noindent Finally, the positivity condition on a standard barcode corresponds to a positivity condition of its area. Therefore
\begin{align*} 
0 = M_{h,k} = S_{h,k} + A_{h,k} & \iff \ -A_{h,k} = S_{h,k} = \frac{1}{2}(d_h-b_h)(d_k-b_k) \\
& \iff \ I_h \cap I_k = \emptyset \text{ and $(I_h,I_k)$ standard such that } A_{h,k} < 0. \qedhere
\end{align*}
\end{proof}

\section{Naive signature varieties}\label{section: the naive signature variety}

In this section we turn our focus on the maps $\sigma^{(k)}\circ\iota_N: \BBar_m \rightarrow (\mathbb R^m)^{\otimes k}$ and the geometry of the naive signature varieties 
$\NN_{m,k}\subseteq  (\mathbb R^m)^{\otimes k}$
for every $m$ and $k$. In particular, we study the fibers of $\sigma^{(k)}\circ\iota_N$, the dimension of $\NN_{m,k}$ and the number of its irreducible components. \Cref{remark: 2-barcode as projection of m-barcode} is the key point that will allow us to reduce to the case $m=2$. For these purposes, for $k\geq 3$ we consider the subset
\[ \mathcal{N}_{m,k,h}^\circ = \{ (\sigma^{k}(\iota_N(B)), \sigma^{h}(\iota_N(B))) \mid B \in \BBar_m \} \subseteq \NN_{m,k}\times \NN_{m,h} \]
and, for $h=1$, the restriction of the rational map \eqref{eq: rational map from k-universal to k-h universal} to such subset 
\begin{equation}\label{equation: phi per i naive} 
\phi_{k,1}: \NN_{m,k,1}^\circ \dashrightarrow \NN_{m,k-1}^\circ
\end{equation} 
By \Cref{proposition: properties of naive paths}\eqref{item: naive nonnegative loop treelike} naive paths are not loops, so 
$\phi_{k,1}$ is defined everywhere. As shown in \Cref{lemma:area formulas}, $\sigma^{(k)}\circ\iota_N$ is defined in a different way on each patch of $\BBar_m$, thus $\NN_{m,k}$ is not necessarily irreducible. Indeed, in \Cref{example: N23 ha quattro componenti} we check that the signature variety $\NN_{2,3}$ has four irreducible components, as many as the number of patches, pairwise isomorphic.


\begin{proposition}
\label{prop: naive embedding is always injective}
Let $A=([a_1,c_1),\dots,[a_m,c_m))$ and $B=([b_1,d_1),\dots,[b_m,d_m))$ be two barcodes. 
The following are equivalent:
\begin{enumerate}
\item $B$ is a translation of $A$, that is, there exists $\lambda\in\R$ such that $A=([b_1-\lambda,d_1-\lambda),\dots,[b_m-\lambda,d_m-\lambda))$;
\item the path $\iota_N(A)$ is a reparameterization of the path $\iota_N(B)$; 
\item $\sigma^{(2)}(\iota_N(A))=\sigma^{(2)}(\iota_N(B))$.
\end{enumerate}
\begin{proof}
$(1)\Rightarrow (2)$ follows from \Cref{proposition: properties of naive paths}, while $(2)\Rightarrow (3)$ comes from \cite[Theorem 4.1]{chenuniqueness}. Now we assume that $(3)$ holds and we prove $(1)$ by induction on $m$. For $m=2$, this is \Cref{example: naive embedding m=2}. Let $m\ge 3$ and $\sigma^{(2)}(\iota_N(A))=\sigma^{(2)}(\iota_N(B))$. Let $X:[0,1]\to\R^{m-1}$ be the projection of $\iota_N(A)$ onto the first $m-1$ coordinates. By \Cref{remark: 2-barcode as projection of m-barcode}, $X$ is the naive path  of the barcode $([a_1,c_1),\dots,[a_{m-1},c_{m-1}))$. In the same way, the projection $Y:[0,1]\to \R^{m-1}$ of $\iota_N(B)$ onto the first $m-1$ coordinates  is the naive path  of the barcode $([b_1,d_1),\dots,[b_{m-1},d_{m-1}))$. By construction $\sigma^{(2)}(X)=\sigma^{(2)}(Y)$, so $X$ is a translation of $Y$ by induction hypothesis. Thus there exists $\lambda\in\R$ such that $a_i=b_i-\lambda$ for every $i\in\{1,\dots,m-1\}$. Now we consider the projection onto the last $m-1$ coordinates and we repeat the argument to deduce that there exists $\mu\in\C$  such that $a_i=b_i-\mu$ for every $i\in\{2,\dots,m\}$. Hence $a_i=b_i-\mu=b_i-\lambda$ for every $i\in\{2,\dots,m-1\}$. This implies that $\lambda=\mu$ and therefore $a_i=b_i-\lambda$ for every $i\in\{1,\dots,m\}$.
\end{proof}
\end{proposition}

Now we generalize \Cref{prop: naive embedding is always injective} to higher order signatures.

\begin{theorem}\label{thm: the naif embedding è iniettivo per ogni k}
If 
$m$ and $k$ are positive integers, then the composition
\[\sigma^{(k)}\circ\iota_N:\BBar_m\rightarrow (\R^m)^{\ot k}
\]
is injective up to translation of the barcode. Moreover
\begin{enumerate}
\item every irreducible component of $\NN_{m,k}\subseteq (\mathbb R^m)^{\otimes k}$ has dimension $2m-1$.
\item $\NN_{2,1}$ and $\NN_{2,2}$ are irreducible, while $\NN_{2,k}$ has four irreducible pairwise isomorphic components for every $k\geq 3$. More precisely the component of standard negative barcodes is isomorphic to the one of standard positive barcodes, and the two components of nested barcodes are isomorphic to each other.
\end{enumerate}
\end{theorem}
\begin{proof}
We prove the first statement by induction on $k$. The case $k=2$ is \Cref{prop: naive embedding is always injective}. Now let $k\ge 2$ and assume that $\sigma^{(k-1)}\circ \iota_N$ is injective up to translation. If $\sigma^{(k)}(\iota_N(B))=\sigma^{(k)}(\iota_N(B'))$, then their first signature is the same up to a sign \cite[proof of Theorem 6.1]{AFS19}. But first signatures of naive paths have non-negative entries by \Cref{proposition: properties of naive paths}\eqref{item: naive nonnegative loop treelike}, hence $\sigma^{(1)}(\iota_N(B))=\sigma^{(1)}(\iota_N(B'))$. By applying the map \eqref{equation: phi per i naive} we get $\sigma^{(k-1)}(\iota_N(B))=\sigma^{(k-1)}(\iota_N(B'))$. By inductive hypothesis we conclude that $B$ and $B'$ coincide up to translation.

Now we consider the number of irreducible components. Observe that $\NN_{2,1}=\mathbb R^m$, while \Cref{lemma: 2 barcode recovery from sigma 2} implies that the only polynomial condition that elements of $\NN_{2,2}$ have to satisfy is having a symmetric part of rank one, hence $\NN_{2,2}=\U_{2,2}$, which is irreducible. Now we prove the third statement by induction on $k\ge 3$. In \Cref{example: N23 ha quattro componenti} we explicitly compute that $\NN_{2,3}$ has four components. Assume that $k\ge 4$.  According to \Cref{definition: standard and nested} $\BBar_{2}$ has four patches, hence $\NN_{2,k}$ has at most four components. Moreover $\NN_{2,1}$ is irreducible, so the domain $\NN_{2,k,1}^\circ$ of the rational map $\phi_{k,1}$ in \eqref{equation: phi per i naive} has as many irreducible components as $\NN_{2,k}^\circ$. On the other hand, the number of irreducible components can only decrease when we apply the regular map \eqref{equation: phi per i naive}. Therefore $\NN_{2,k}$ has at least as many components as $\NN_{2,k-1}$ that is four, by induction hypothesis.

The last statement 
follows from the fact that positive standard and negative standard barcodes (\Cref{item: area standaard+,item: area standaard-} in \Cref{lemma:area formulas}) respectively the two cases of nested barcodes (\Cref{item: area nested horiz,item: area nested vert} of \Cref{lemma:area formulas}), only differ up to permutation of coordinates, and the signature map is equivariant with respect to change of coordinates. More precisely, the permutation switching two classes of paths extends to a linear isomorphism of $(\mathbb R^2)^{\otimes k}$ that switches the corresponding irreducible components of $\mathcal{N}_{2,k}$.
\end{proof}

\begin{remark}
Let $k\geq 3$. The intersection of the two components of $\mathcal{N}_{2,k}$ corresponding to the patches \eqref{item: area standaard-} and \eqref{item: area nested horiz} is the set of $k$-th signatures of barcodes $
([0,d_1),[b_2,d_2))\in\Bbar_2$ such that $b_2\le d_1=d_2$: by \Cref{prop: naive embedding is always injective}, such intersection has dimension $2$. Similarly, the intersection of the two components of $\mathcal{N}_{2,k}$ corresponding to the patches \eqref{item: area standaard+} and \eqref{item: area nested vert} also has dimension $2$. 
On the other hand, the intersection of the components corresponding to the patches components \eqref{item: area standaard-} and \eqref{item: area standaard+} is smaller. Indeed, it corresponds to barcodes $
([0,d_1),[b_2,d_2))\in\Bbar_2$ such that $0=b_2\le d_1=d_2$, whose corresponding path is the segment defined by the vector $d_1e_1 + d_1e_2$. By \eqref{eq: signature of a segment}, the intersection of these two components is a Veronese affine curve. The same holds for the intersection of the components \eqref{item: area nested horiz} and \eqref{item: area nested vert}.
\end{remark}

Now that we know the dimension of every irreducible component of $\NN_{m,k}$, the next natural question is how many components there are. This number is at most the number of patches in $\Bbar_m$. We expect that equality holds, and \Cref{thm: the naif embedding è iniettivo per ogni k} confirms that the expectation is correct when $m=2$. For $m\ge 3$, our induction argument works in the same way: the number of components of $\NN_{m,k}$ is at least the number of components of $\NN_{m,k-1}$. However, the base step of induction would require us to show that $\NN_{m,2}$ has as many components as $\Bbar_m$ has patches. The difficulty here is that the number of patches grows quickly when $m$ increases.

We conclude this section by comparing $\NN_{m,k}$ with the \emph{piecewise linear signature varieties} introduced in \cite{AFS19}. Since naive persistence paths are piecewise linear with at most $2m-1$ pieces by \Cref{proposition: properties of naive paths}, $\NN_{m,k}$ is a reducible subvariety of the piecewise linear signature variety $\LL_{m,k,2m-1}$ from \cite[Section 5.1]{AFS19}, which we denote by ${\rm{Pwl}}_{m,k,2m-1}$. Further, since ${\rm{Pwl}}_{m,k,2m-1}$  is irreducible, it properly contains  $\NN_{m,k}$, with the exception of $\NN_{2,2}=\rm{Pwl}_{2,2,3}=\U_{2,2}$. 


\section{Landscape persistence paths}\label{section: landscapes}

We move our attention to the landscape persistent map. We start by describing some basic properties of landscape paths that will be useful to study the varieties of their signature tensors. As for naive paths, we will study the Lévy areas of such paths and we use them to distinguish different component of the set of landscape persistence paths.

Landscape paths are formally defined in \cite[Definition 3.3]{CNO2020}. In this paper we will use the following equivalent graphical construction, discussed in \cite[Section 3.1]{CNO2020}.

\begin{definition}\label{remark: graphical construction landscape}\label{definition: landscape level}\label{definition: landscape path}Let $B=([b_1,d_1) , \ldots , [b_m,d_m))$ be an $m$-barcode. For every $i\in\{1,\dots,m\}$, consider 
the point
$
(b_i,d_i)\in \mathbb R^2$. By definition, each of these $m$ points lies above the line $x=y$ in $\mathbb R^2$. Its projections onto such line define a right triangle of vertices $(b_i,b_i)$,  $(d_i,d_i)$ and $(b_i,d_i)$. 
Up to rotation and rescaling, we regard it as the triangle with vertices $(b_i,0)$, $(d_i,0)$ and $(\frac{b_i+d_i}{2},b_i+\frac{b_i+d_i}{2})$
. 
The \emph{persistence landscape} of $B$ is the union of the sides of these $m$ triangles. This image might resemble a sequence of mountains and it explains the term ''landscape". Following this analogy, the point $P_i=(\frac{b_i+d_i}{2},b_i+\frac{b_i+d_i}{2})
$ is called the $i$-th \emph{peak} of the landscape. If there exist 
$i,j\in\{1,\dots,m\}$ such that $b_i\le d_j$, then the point $(b_i,d_j)$ is called a \emph{valley}.  If we set $\{s_0,\dots, s_k\}$ to be the projections of all the extremes of the interval, all the peaks and all the valleys, then for every $i\in\{1,\dots,k\}$ let $X_i:[s_{i-1},s_i]\rightarrow\R^m$ be the segment $X_i(t)=t\cdot (a_1,\dots,a_m)$, where $a_j$ takes value $-1$, 1 or 0 depending on whethere the $j$-th level is decreasing, increasing or inactive. The \emph{landscape persistence path} associated to $B$ is $\iota_L(B)=X_1\sqcup\dots\sqcup X_k$.\end{definition}

\begin{example}\label{example: graphical construction landscape}
We construct the landscape path associated to the barcode 
$B=([1,4),[3,6),[2,8))$. First we draw the birth-death points and we project them on the diagonal as shown in \cref{figura: punti nascita e morte nel piano}.  Then we regard our picture in such a way that the diagonal of equation $x=y$ becomes the horizontal axis
. In this case we also get two valleys $V_1$ and $V_2$, corresponding to the points $(2,4)$ and $(3,4)$
.
\begin{figure}[H]
    \begin{center}
        \begin{subfigure}[l]{0.45\linewidth}
            \centering
           \begin{tikzpicture}[scale=.5]
\draw[-stealth] (-0.5, 0) -- (8.5,0);
\draw[-stealth] ( 0,-0.5) -- (0,8.5);
\draw (-0.5,-0.5) -- (8.5,8.5);
\filldraw (1,4) circle (1pt) node[anchor=south]{\small{$(1,4)$}};
\filldraw (2,8) circle (1pt) node[anchor=south]{\small{$(2,8)$}};
\draw[dotted] (2, 8) -- (2,0);
\draw[dotted] (1, 4) -- (1,0);
\draw[dotted] (0, 8) -- (8,8);
\draw[dotted] (0, 4) -- (4,4);
\draw[dotted] (3,6) -- (6,6);
\draw[dotted] (3, 6) -- (3,3);
\filldraw (2,0) circle (1pt) node[anchor=north]{\small{$2$}};
\filldraw (1,0) circle (1pt) node[anchor=north]{\small{$1$}};
\filldraw (0,8) circle (1pt) node[anchor=east]{\small{$8$}};
\filldraw (0,4) circle (1pt) node[anchor=east]{\small{$4$}};
\filldraw (8,8) circle (1pt) node[anchor=west]{\small{$(8,8)$}};
\filldraw (6,6) circle (1pt) node[anchor=west]{\small{$(6,6)$}};
\filldraw (3,3) circle (1pt) node[anchor=west]{\small{$(3,3)$}};
\filldraw (4,4) circle (1pt) node[anchor=west]{\small{$(4,4)$}};
\filldraw (1,1) circle (1pt) node[anchor=west]{\small{$(1,1)$}};
\filldraw (2,2) circle (1pt) node[anchor=west]{\small{$(2,2)$}};
\filldraw (2,4) circle (1pt)
;\filldraw (3,4) circle (1pt)
;
\filldraw (3,6) circle (1pt) node[anchor=south]{\small{$(3,6)$}};
\end{tikzpicture}
		      \label{figura: punti nascita e morte nel piano}
        \end{subfigure}
        \hfill
	    \begin{subfigure}[r]{0.45\linewidth}
            \centering
           \begin{tikzpicture}[scale=0.9]
\draw (0.5, 0) -- (8.5,0);
\draw[thick,color=red] (1,0)-- (2.5,1.5) -- (3,1)--(5,3)--(8,0);
\draw[thick,dashed,color=blue] (2,0)-- (3,1) -- (3.5,0.5) -- (4.5,1.5) -- (6,0);
\draw[thick,dotted]  (3,0) -- (3.5,0.5) -- (4,0);
 \draw[dotted] (2,0)-- (2,1);
 \draw[dotted] (2.5,0)-- (2.5,1.5);
 \draw[dotted] (4,0)-- (4,2);
 \draw[dotted] (4.5,2.5) --(4.5,0);
\draw[dotted] (3.5,1.5) --(3.5,0);
\draw[dotted] (5,3) --(5,0);
\draw[dotted] (6,2) --(6,0);
 \draw[dotted] (3,1) --(3,0);
\filldraw (1,0) circle (1pt) node[anchor=north]{$1$};
\filldraw (8,0) circle (1pt) node[anchor=north]{$8$};
\filldraw (2,0) circle (1pt) node[anchor=north]{$2$};
\filldraw (4,0) circle (1pt) node[anchor=north]{$4$};
\filldraw (2.5,1.5) circle (1pt) node[anchor=east]{$P_1$};
\filldraw (5,3) circle (1pt) node[anchor=south]{$P_2$};
\filldraw (3,1) circle (1pt) node[anchor=south]{$V_1$};
\filldraw (3.5,0.5) circle (1pt) node[anchor=south]{$V_2$};
\filldraw (3,0) circle (1pt) node[anchor=north]{$3$};
\filldraw (6,0) circle (1pt) node[anchor=north]{$6$};
\filldraw (4.5,1.5) circle (1pt) node[anchor=west]{$P_3$};
\end{tikzpicture}
		      \label{figura: costruzione landscape}
        \end{subfigure}
    \end{center}
    \caption{}
\end{figure}
Then $\iota_L(B)$ is the concatenation of the nine segments
{\footnotesize \begin{align*}
\begin{pmatrix}
1\\0\\0
\end{pmatrix}, \frac12\begin{pmatrix}
1\\1\\0
\end{pmatrix}, \frac12\begin{pmatrix}
-1\\1\\0
\end{pmatrix}, \frac12\begin{pmatrix}
1\\-1\\1
\end{pmatrix}, \frac12\begin{pmatrix}
1\\1\\-1
\end{pmatrix}, \frac12\begin{pmatrix}
1\\1\\0
\end{pmatrix}, \frac12\begin{pmatrix}
1\\-1\\0
\end{pmatrix}, \begin{pmatrix}
-1\\-1\\0
\end{pmatrix}, 2\begin{pmatrix}
-1\\0\\0
\end{pmatrix}.
\end{align*} }
\end{example}

In the next proposition we collect the first properties of landscape paths.

\begin{proposition}\label{proposition: properties of landscape paths}
Let $B=([b_1,d_1), \ldots , [b_m,d_m))\in\BBar_m$ be a barcode.
\begin{enumerate}

\item\label{item: landscape invariant under translation} 
If $\lambda\in\R$ and $C=([b_1+\lambda,d_1+\lambda), \ldots , [b_m+\lambda,d_m+\lambda) )$, then $\iota_L(B)=\iota_L(C)$.

\item\label{item: landscape invariant under permutation} 
If $\tau$ is a permutation and $C=([b_{\tau(1)},d_{\tau(1)}), \ldots , [b_{\tau(m)},d_{\tau(m)}))$, then $\iota_L(B)=\iota_L(C)$.

\item\label{item: landscape nonnegative loop treelike} 
$\iota_L(B)$ takes values in $(\R_{\ge 0})^m$ and it is a loop.

\item\label{item: landscape treelike} Suppose that for some $i\in\{1,\dots,m\}$ there exists  $t\in (b_i,d_i)$ and exists $\varepsilon>0$ such that, in the interval $[t-\varepsilon,t+\varepsilon]$, the landscape is symmetric with respect to $t$. 
Let $C$  be the barcode corresponding to the landscape obtained by removing the corresponding part. Then $\iota_L(B)$ is tree-like equivalent to $\iota_L(C)$.

\item\label{item: landscape inverse and concatenation}
Landscape paths are closed under concatenation and inversion.

\item\label{item: landscape maximum number of steps} $\iota_L(B)$ is piecewise linear with at most $3m-1+\binom{m}{2}$ steps.

\end{enumerate}
\begin{proof}

(\Cref{item: landscape invariant under translation,item: landscape invariant under permutation}) 
\Cref{definition: landscape path} is independent on translation of $B$ and permutation of its intervals
.

(\Cref{item: landscape nonnegative loop treelike}) 
Consider the first coordinate. After the first step the first coordinate is non-negative and, since the landscape never goes below zero, it stays non-negative after each next step. After the last step the landscape goes back to the ground, so the last coordinate of the endpoint is zero. The same is true for each of the other coordinates. 

(\Cref{item: landscape treelike}) By definition, along the subpath corresponding to $[t-\varepsilon,t+\varepsilon]$, $\iota_L(B)$ has a tree-like excursion.

(\Cref{item: landscape inverse and concatenation})
Fixed $A=([a_1,c_1), \dots , [a_m,c_m))\in\BBar_m$, we show that $\iota_L(A)\sqcup\iota_L(B)$ is a landscape path. Let $\bar{c}=\max\{c_1,\dots,c_m\}$ and let 
\[C=([a_1,c_1), \dots , [a_m,c_m),[\bar{c},d_1+\bar{c}-b_1),\dots,[b_m+\bar{c}-b_1,d_m+\bar{c}-b_1)
)\in\BBar_{2m}.
\]
Then the landscape associated to $C$ is obtained by drawing the landscape $A$ followed by the landscape $B$. 
By construction $\iota_L(C)=\iota_L(A)\sqcup\iota_L(B)$. Since  $A$ and $B$ have at most $m$ levels,  $C$ has at most $m$ levels as well. 

Now we prove that $\overleftarrow{\iota_L(B)}$ is also a landscape path. Let $d=\max\{d_1,\dots,d_m\}$ and let
\[D=\left(\left[d-\frac{d_1-b_1}{2},d+\frac{d_1-b_1}{2}\right),
\dots,\left[d-\frac{d_m-b_m}{2},d+\frac{d_m-b_m}{2}\right)\right).\]
The peaks of $D$ are symmetric to the peaks of $B$ with respect to the line of equation $y=2\bar{c}-x$. By construction $\iota_L(D)=\overleftarrow{\iota_L(B)}$. 

(\Cref{item: landscape maximum number of steps})
By \Cref{remark: graphical construction landscape} $\iota_L(B)$ is piecewise linear and in order to bound the steps we need to bound the number of interval endpoints, peaks and valleys. Since there are at most $2m$ birth-death points $b_1,\dots,b_m,d_1,\dots,d_m$, $m$ peaks and $\binom{m}{2}$ valleys, $\iota_L(B)$ is a concatenation of at most $2m+m+\binom{m}{2}-1$ steps. 
\qedhere
\end{proof}
\end{proposition}


We  note that \Cref{proposition: properties of landscape paths}\eqref{item: landscape maximum number of steps} is sharp since for $m=3$ the path $b_1< b_2< b_3<\frac{b_1+d_1}{2}<\frac{b_2+d_2}{2}<\frac{b_3+d_3}{2}< d_1< d_2< d_3$ has indeed 11 steps. However, as we will see in \Cref{example: area formula for landscape}, for $m=2$ every landscape path is tree-like equivalent to a path with at most 5 steps.

\begin{example}\label{example: area formula for landscape} We want to have an equivalent of \Cref{lemma:area formulas} for landscape paths. Thanks to \Cref{proposition: properties of landscape paths} it is not restrictive to assume that $0=b_1\le b_2$.

\begin{enumerate}
\item\label{item: 2landscape matrioska a sinistra} Let $0=b_1\le b_2\le \frac{b_2+d_2}{2}\le \frac{d_1}{2}\le d_2\le d_1$. Up to tree-like equivalence, the landscapes and the corresponding persistence paths  are  
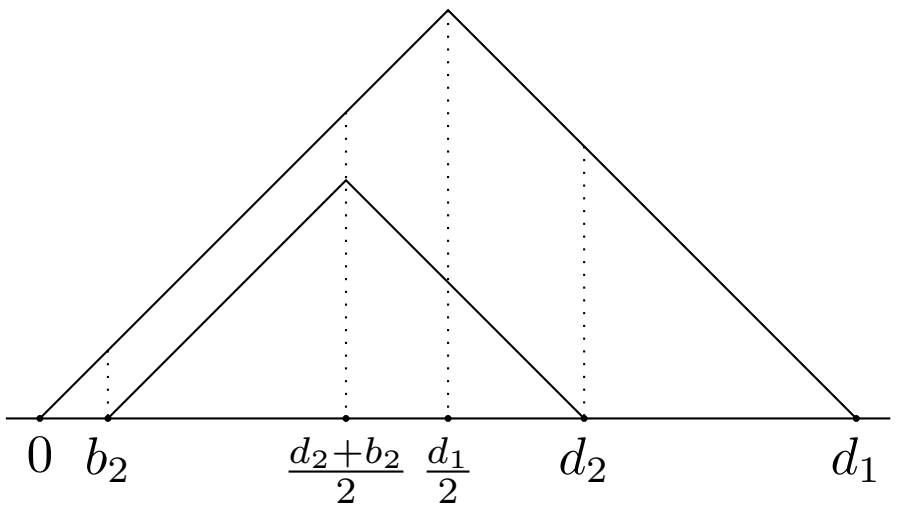
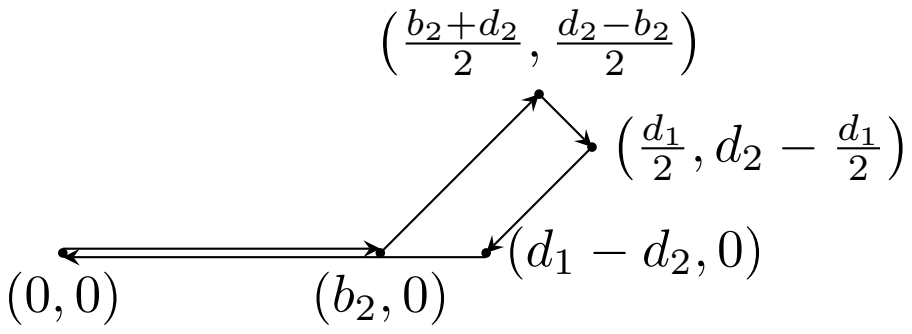
\begin{figure}[H]
    \begin{center}
        \begin{subfigure}[l]{0.45\linewidth}
            \centering
            \begin{tikzpicture}[scale=.45]
                \draw (-0.5, 0) -- (12.5,0);
                \draw (0, 0) -- (6,6) --(12,0);
                \draw (1, 0) -- (4.5,3.5) --(8,0);
                \draw[dotted] (6,6) -- (6,0);
                \draw[dotted] (8,4) -- (8,0);
                \draw[dotted] (1,1) -- (1,0);
                \draw[dotted] (4.5,4.5) -- (4.5,0);
                \filldraw (0,0) circle (1pt) node[anchor=north]{$0$};
                \filldraw (6,0) circle (1pt) node[anchor=north]{$\frac{d_1}{2}$};
                \filldraw (4.5,0) circle (1pt) node[anchor=north]{$\frac{d_2+b_2}{2}$};
                \filldraw (12,0) circle (1pt) node[anchor=north]{$d_1$};
                \filldraw (1,0) circle (1pt) node[anchor=north]{$b_2$};
                \filldraw (8,0) circle (1pt) node[anchor=north]{$d_2$};
            \end{tikzpicture}
        \end{subfigure}
        \hfill
	    \begin{subfigure}[r]{0.5\linewidth}
            \centering
            \begin{tikzpicture}[scale=.7]
                \draw[-stealth] (0,  0.04) -- (3, 0.04);\draw[-stealth] (3,0)--(4.5,1.5);\draw[-stealth](4.5,1.5)--(5,1);\draw[-stealth](5,1)-- (4,0);\draw[-stealth] (4,-0.04)-- (0,-0.04);
                \filldraw (0,0) circle (1pt) node[anchor=north]{$(0,0)$};
                \filldraw (3,0) circle (1pt) node[anchor=north]{$(b_2,0)$};
                \filldraw (4,0) circle (1pt) node[anchor=west]{$(d_1-d_2,0)$};
                \filldraw (5,1) circle (1pt) node[anchor=west]{$\left(\frac{d_1}{2},d_2-\frac{d_1}{2}\right)$};
                \filldraw (4.5,1.5) circle (1pt) node[anchor=south]{$\left(\frac{b_2+d_2}{2},\frac{d_2-b_2}{2}\right)$};
            \end{tikzpicture}           
        \end{subfigure}
    \end{center}
\end{figure}
and the Lévy area of the path is $\frac{1}{4}(d_2-b_2)^2-\frac{1}{4}\left(2d_2-d_1\right)^2$.
\item \label{item: 2landscape matrioska a destra} Let $0=b_1\le b_2\le \frac{d_1}{2}\le \frac{b_2+d_2}{2}\le d_2\le d_1$. Up to tree-like equivalence, the landscapes and the corresponding persistence paths  are  
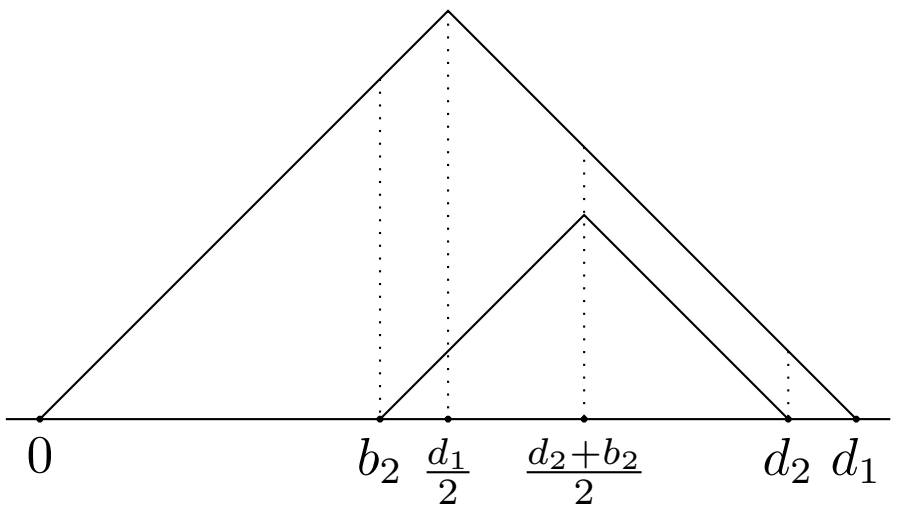
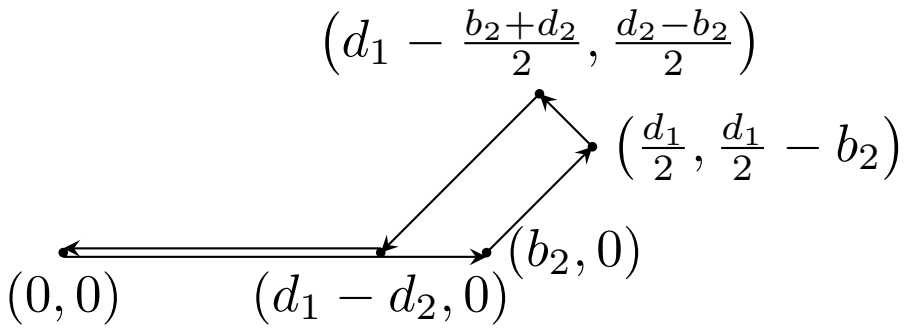
\begin{figure}[H]
    \begin{center}
        \begin{subfigure}[l]{0.45\linewidth}
            \centering
            \begin{tikzpicture}[scale=.45]
                \draw (-0.5, 0) -- (12.5,0);
                \draw (0, 0) -- (6,6) --(12,0);
                \draw (5, 0) -- (8,3) --(11,0);
                \draw[dotted] (6,6) -- (6,0);
                \draw[dotted] (8,4) -- (8,0);
                \draw[dotted] (11,1) -- (11,0);
                \draw[dotted] (5,5) -- (5,0);
                \filldraw (0,0) circle (1pt) node[anchor=north]{$0$};
                \filldraw (6,0) circle (1pt) node[anchor=north]{$\frac{d_1}{2}$};
                \filldraw (8,0) circle (1pt) node[anchor=north]{$\frac{d_2+b_2}{2}$};
                \filldraw (12,0) circle (1pt) node[anchor=north]{$d_1$};
                \filldraw (5,0) circle (1pt) node[anchor=north]{$b_2$};
                \filldraw (11,0) circle (1pt) node[anchor=north]{$d_2$};
            \end{tikzpicture}
        \end{subfigure}
        \hfill
	    \begin{subfigure}[r]{0.5\linewidth}
            \centering
            \begin{tikzpicture}[scale=.7]
                \draw[stealth-] (0,  0.04) -- (3, 0.04);\draw[stealth-] (3,0)--(4.5,1.5);\draw[stealth-](4.5,1.5)--(5,1);\draw[stealth-](5,1)-- (4,0);\draw[stealth-] (4,-0.04)-- (0,-0.04);
                \filldraw (0,0) circle (1pt) node[anchor=north]{$(0,0)$};
                \filldraw (4,0) circle (1pt) node[anchor=west]{$(b_2,0)$};
                \filldraw (3,0) circle (1pt) node[anchor=north]{$(d_1-d_2,0)$};
                \filldraw (5,1) circle (1pt) node[anchor=west]{$\left(\frac{d_1}{2},\frac{d_1}{2}-b_2\right)$};
                \filldraw (4.5,1.5) circle (1pt) node[anchor=south]{$\left(d_1-\frac{b_2+d_2}{2},\frac{d_2-b_2}{2}\right)$};   
            \end{tikzpicture}           
        \end{subfigure}
    \end{center}
\end{figure}
\noindent and the Lévy area of the path is $-\left(\frac{1}{4}(d_2-b_2)^2-\frac{1}{4}\left(d_1-2b_2\right)^2\right)$. Again, observe that paths of type \eqref{item: 2landscape matrioska a destra} are inverse of paths of type \eqref{item: 2landscape matrioska a sinistra}.
\item\label{item: 2landscape matrioska spostato a sinistra} Let $0=b_1\le b_2\le d_2\le \frac{d_1}{2}\le d_1$. Up to tree-like equivalence, the landscapes and the corresponding persistence paths are  
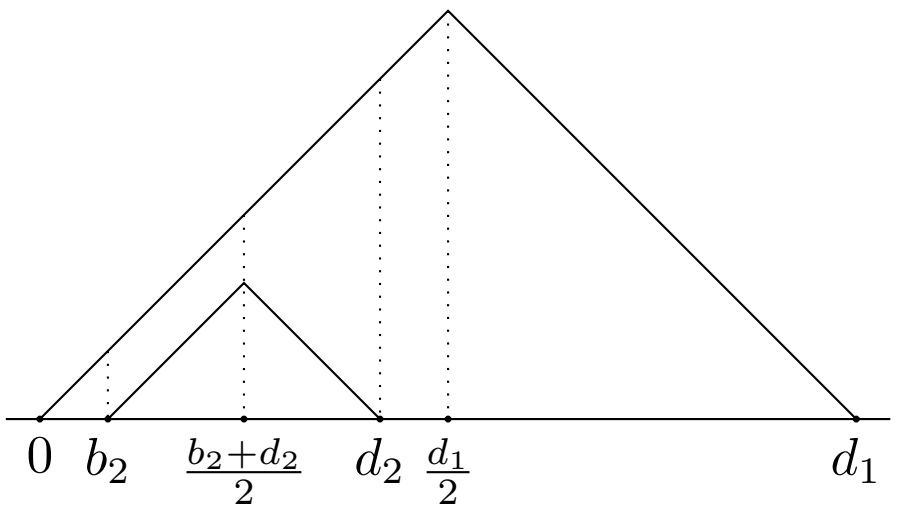
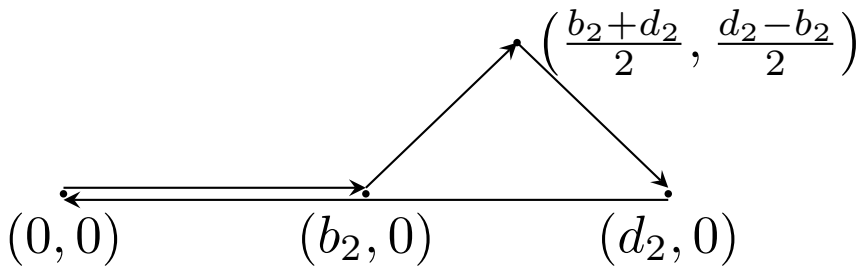
\begin{figure}[H]
    \begin{center}
        \begin{subfigure}[l]{0.45\linewidth}
            \centering
            \begin{tikzpicture}[scale=.45]
                \draw (-0.5, 0) -- (12.5,0);
                \draw (0, 0) -- (6,6) --(12,0);
                \draw (1, 0) -- (3,2) --(5,0);
                \draw[dotted] (6,6) -- (6,0);
                \draw[dotted] (3,3) -- (3,0);
                \draw[dotted] (5,5) -- (5,0);
                \draw[dotted] (1,1) -- (1,0);
                \filldraw (0,0) circle (1pt) node[anchor=north]{$0$};
                \filldraw (1,0) circle (1pt) node[anchor=north]{$b_2$};
                \filldraw (3,0) circle (1pt) node[anchor=north]{$\frac{b_2+d_2}{2}$};
                \filldraw (5,0) circle (1pt) node[anchor=north]{$d_2$};
                \filldraw (6,0) circle (1pt) node[anchor=north]{$\frac{d_1}{2}$};
                \filldraw (12,0) circle (1pt) node[anchor=north]{$d_1$};
            \end{tikzpicture}
        \end{subfigure}
        \hfill
	    \begin{subfigure}[r]{0.5\linewidth}
            \centering
            \begin{tikzpicture}[scale=.5]
                \draw[-stealth] (0, 0.08) -- (4,0.08);
                \draw[-stealth] (4,0.08)--(6,2);
                \draw[-stealth] (6,2)--(8,0.08);
                \draw[-stealth] (8,-0.08)--(0,-0.08);
                \filldraw (0,0) circle (1pt) node[anchor=north]{$(0,0)$};
                \filldraw (8,0) circle (1pt) node[anchor=north]{$(d_2,0)$};
                \filldraw (4,0) circle (1pt) node[anchor=north]{$(b_2,0)$};
                \filldraw (6,2) circle (1pt) node[anchor=west]{$\left(\frac{b_2+d_2}{2},\frac{d_2-b_2}{2}\right)$};
            \end{tikzpicture}           
        \end{subfigure}
    \end{center}
\end{figure}
\noindent and the Lévy area of the path is $\frac12(d_2-b_2)\cdot\frac{d_2-b_2}{2}=\left(\frac{d_2-b_2}{2}\right)^2$. Observe that every landscape path of this kind can be arbitrarily approximated by a family of paths of type \eqref{item: 2landscape matrioska a sinistra}. More precisely, if we take a path of type \eqref{item: 2landscape matrioska a sinistra} and we let $d_1$ go to $2d_2$, then we obtain a path of type \eqref{item: 2landscape matrioska spostato a sinistra}.
\item\label{item: 2landscape matrioska spostato a destra}  Let $0=b_1\le \frac{d_1}{2}\le b_2\le d_2\le d_1$. Up to tree-like equivalence, the landscapes and the corresponding persistence paths  are  
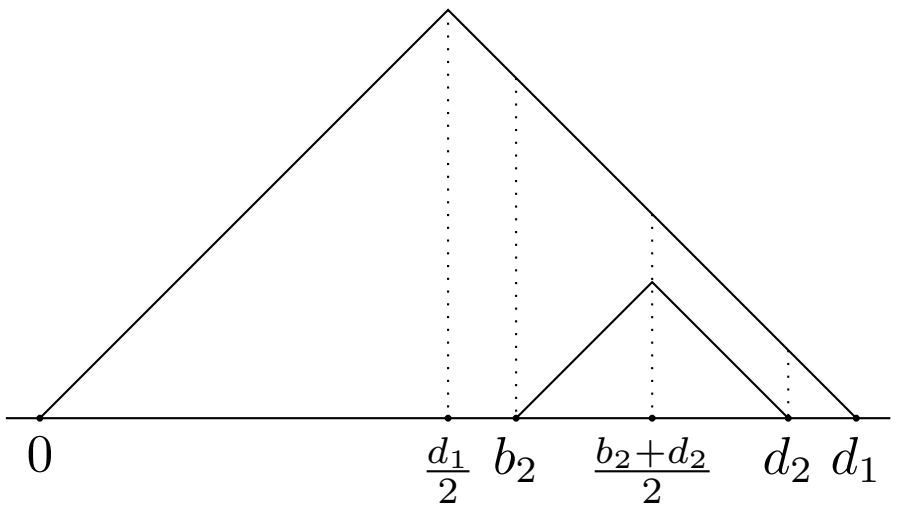
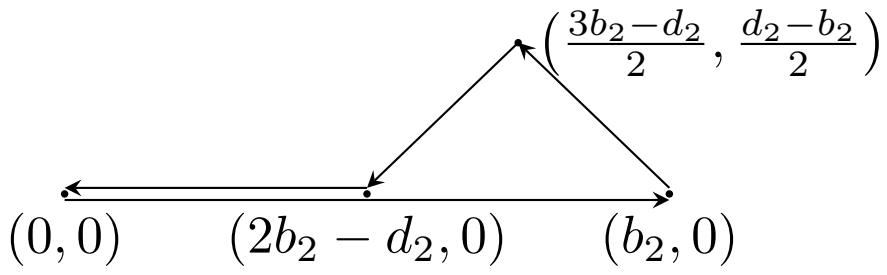
\begin{figure}[H]
\begin{center}
   \begin{subfigure}[l]{0.45\linewidth}
      \centering
     \begin{tikzpicture}[scale=.45]
        \draw (-0.5, 0) -- (12.5,0);
         \draw (0, 0) -- (6,6) --(12,0);
          \draw (7, 0) -- (9,2) --(11,0);
           \draw[dotted] (6,6) -- (6,0);
                \draw[dotted] (7,5) -- (7,0);
                \draw[dotted] (9,3) -- (9,0);
                \draw[dotted] (11,1) -- (11,0);
                \filldraw (0,0) circle (1pt) node[anchor=north]{$0$};
                \filldraw (7,0) circle (1pt) node[anchor=north]{$b_2$};
                \filldraw (9,0) circle (1pt) node[anchor=north]{$\frac{b_2+d_2}{2}$};
                \filldraw (6,0) circle (1pt) node[anchor=north]{$\frac{d_1}{2}$};
                \filldraw (11,0) circle (1pt) node[anchor=north]{$d_2$};
                \filldraw (12,0) circle (1pt) node[anchor=north]{$d_1$};
            \end{tikzpicture}
        \end{subfigure}
        \hfill
	    \begin{subfigure}[r]{0.5\linewidth}
            \centering
            \begin{tikzpicture}[scale=.5]
                \draw[stealth-] (0, 0.08) -- (4,0.08);
                \draw[stealth-] (4,0.08)--(6,2);
                \draw[stealth-] (6,2)--(8,0.08);
                \draw[stealth-] (8,-0.08)--(0,-0.08);
                \filldraw (0,0) circle (1pt) node[anchor=north]{$(0,0)$};
                \filldraw (8,0) circle (1pt) node[anchor=north]{$(b_2,0)$};
                \filldraw (4,0) circle (1pt) node[anchor=north]{$(2b_2-d_2,0)$};
                \filldraw (6,2) circle (1pt) node[anchor=west]{$\left(\frac{3b_2-d_2}{2},\frac{d_2-b_2}{2}\right)$};
            \end{tikzpicture}           
        \end{subfigure}
    \end{center}
\end{figure}
\noindent and the Lévy area of the path is $-\frac12(d_2-b_2)\cdot\frac{d_2-b_2}{2}=-\left(\frac{d_2-b_2}{2}\right)^2.$ Observe that paths of type \eqref{item: 2landscape matrioska spostato a destra} are inverse of paths of type \eqref{item: 2landscape matrioska spostato a sinistra}. Moreover, just like every path of type \eqref{item: 2landscape matrioska spostato a sinistra} can be arbitrarily approximated by a family of paths of type \eqref{item: 2landscape matrioska a sinistra},  every path of type \eqref{item: 2landscape matrioska spostato a destra} can be arbitrarily approximated by a family of paths of type \eqref{item: 2landscape matrioska a destra}.

\item\label{item: 2landscape largo a destra} For $0=b_1\le b_2\le \frac{d_1}{2}\le d_1\le \frac{d_2+b_2}{2}\le d_2$, we apply \Cref{proposition: properties of landscape paths}\eqref{item: landscape treelike} to observe that the landscape path is equivalent to those of type \eqref{item: 2landscape matrioska spostato a sinistra}.
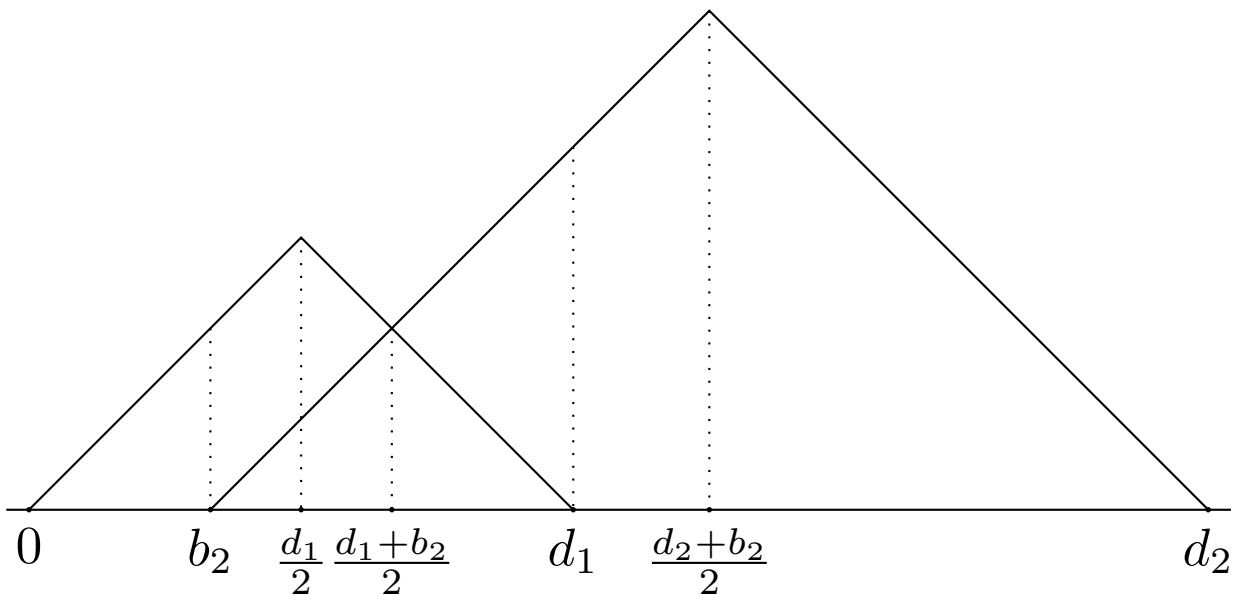
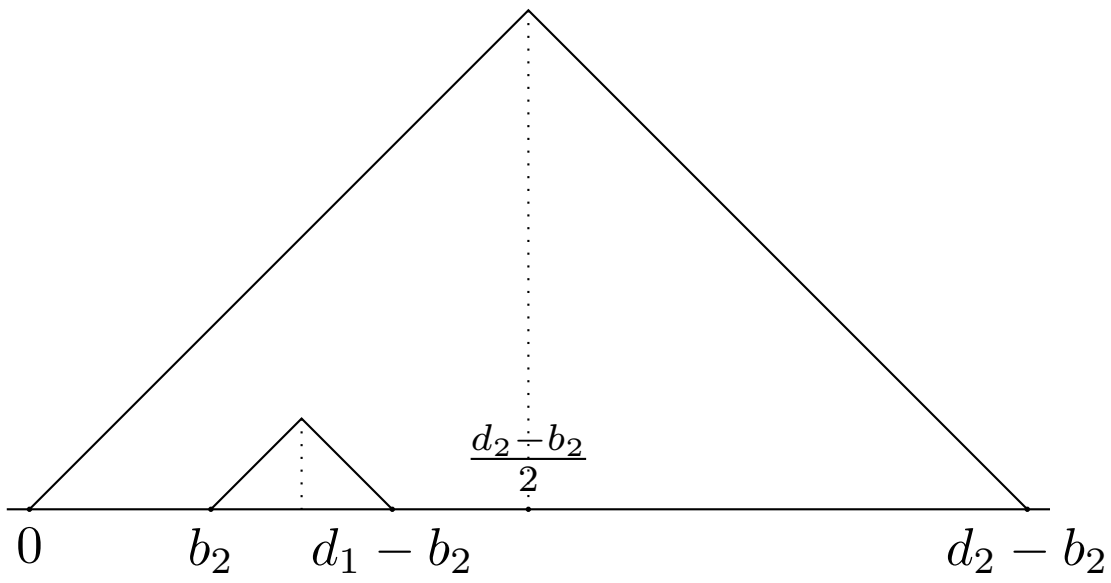
\begin{figure}[H]
\begin{center}
    \begin{subfigure}[l]{0.45\linewidth}
        \centering
        \begin{tikzpicture}[scale=.3]
                \draw (-0.5, 0) -- (26.5,0);
                \draw (0, 0) -- (6,6) --(12,0);
                \draw (4, 0) -- (15,11) --(26,0);
                \draw[dotted] (4, 4) -- (4,0);
                \draw[dotted] (6, 6) -- (6,0);
                \draw[dotted] (8,4) -- (8,0);
                \draw[dotted] (15,11) -- (15,0);
                \draw[dotted] (12, 8) -- (12,0);
                \filldraw (0,0) circle (1pt) node[anchor=north]{$0$};
                \filldraw (6,0) circle (1pt) node[anchor=north]{$\frac{d_1}{2}$};
                \filldraw (4,0) circle (1pt) node[anchor=north]{$b_2$};
                \filldraw (8,0) circle (1pt) node[anchor=north]{$\frac{d_1+b_2}{2}$};
                \filldraw (15,0) circle (1pt) node[anchor=north]{$\frac{d_2+b_2}{2}$};
                \filldraw (12,0) circle (1pt) node[anchor=north]{$d_1$};
                \filldraw (26,0) circle (1pt) node[anchor=north]{$d_2$};
            \end{tikzpicture}
        \end{subfigure}
        \hfill
	    \begin{subfigure}[r]{0.45\linewidth}
            \centering
            \begin{tikzpicture}[scale=.3]
                 \draw (-0.5, 0) -- (22.5,0);
                 \draw (0, 0) -- (11,11) --(22,0);
                 \draw (4, 0) -- (6,2) --(8,0);
                 \draw[dotted] (6, 2) -- (6,0);
                 \draw[dotted] (11,11) -- (11,0);
                \filldraw (0,0) circle (1pt) node[anchor=north]{$0$};
                \filldraw (4,0) circle (1pt) node[anchor=north]{$b_2$};
                \filldraw (11,0) circle (1pt) node[anchor=south]{$\frac{d_2-b_2}{2}$};
                \filldraw (8,0) circle (1pt) node[anchor=north]{$d_1-b_2$};
                \filldraw (22,0) circle (1pt) node[anchor=north]{$d_2-b_2$};
            \end{tikzpicture}           
        \end{subfigure}
    \end{center}
\end{figure}

\item\label{item: 2landscape intrecciato} For $0=b_1\le b_2\le \frac{d_1}{2}\le \frac{d_2+b_2}{2}\le d_1\le d_2$, we apply \Cref{proposition: properties of landscape paths}\eqref{item: landscape treelike} to observe that the landscape path is equivalent to those of type \eqref{item: 2landscape matrioska a sinistra} or \eqref{item: 2landscape matrioska a destra}.
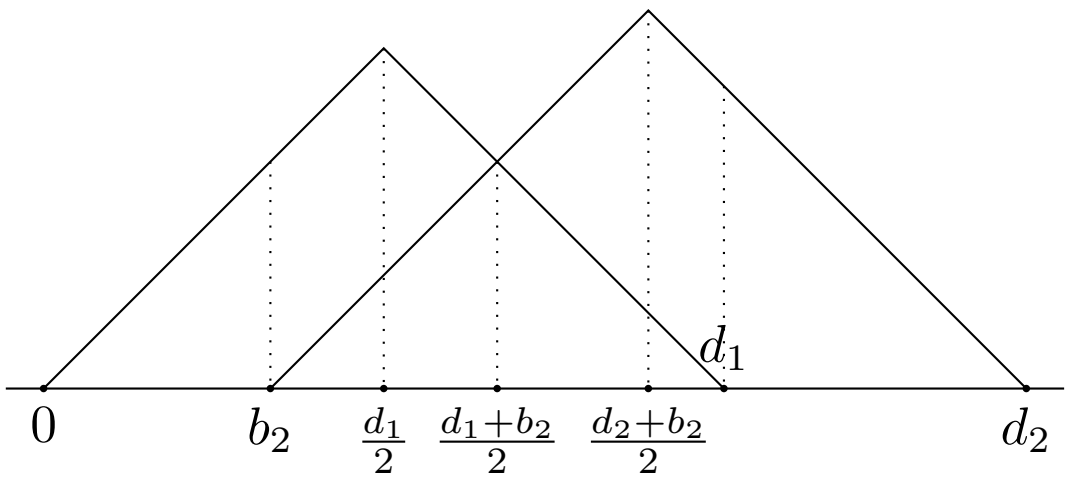
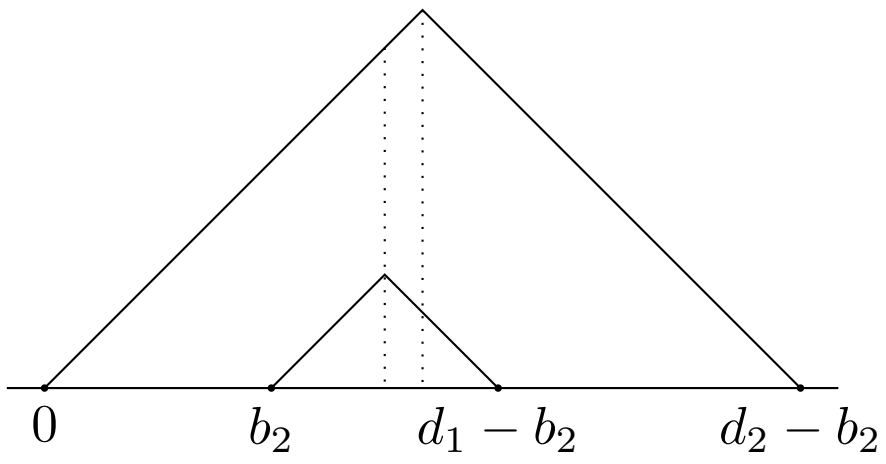
\begin{figure}[H]
    \begin{center}
        \begin{subfigure}[l]{0.45\linewidth}
            \centering
            \begin{tikzpicture}[scale=.5]
                \draw (-0.5, 0) -- (13.5,0);
                    \draw (0, 0) -- (4.5,4.5) --(9,0);
                    \draw (3, 0) -- (8,5) --(13,0);
                    \draw[dotted] (3, 3) -- (3,0);
                    \draw[dotted] (4.5, 4.5) -- (4.5,0);
                    \draw[dotted] (6,3) -- (6,0);
                    \draw[dotted] (8,5) -- (8,0);
                    \draw[dotted] (9,4) -- (9,0);
                    \filldraw (0,0) circle (1pt) node[anchor=north]{$0$};
                    \filldraw (4.5,0) circle (1pt) node[anchor=north]{$\frac{d_1}{2}$};
                    \filldraw (3,0) circle (1pt) node[anchor=north]{$b_2$};
                    \filldraw (6,0) circle (1pt) node[anchor=north]{$\frac{d_1+b_2}{2}$};
                    \filldraw (8,0) circle (1pt) node[anchor=north]{$\frac{d_2+b_2}{2}$};
                    \filldraw (9,0) circle (1pt) node[anchor=south]{$d_1$};
                    \filldraw (13,0) circle (1pt) node[anchor=north]{$d_2$};
            \end{tikzpicture}
        \end{subfigure}
        \hfill
	    \begin{subfigure}[r]{0.45\linewidth}
            \centering
            \begin{tikzpicture}[scale=.5]
                 \draw (-0.5, 0) -- (10.5,0);
                 \draw (0, 0) -- (5,5) --(10,0);
                 \draw (3, 0) -- (4.5,1.5) --(6,0);
                 \draw[dotted] (4.5, 4.5) -- (4.5,0);
                 \draw[dotted] (5,5) -- (5,0);
                \filldraw (0,0) circle (1pt) node[anchor=north]{$0$};
                \filldraw (3,0) circle (1pt) node[anchor=north]{$b_2$};
                \filldraw (6,0) circle (1pt) node[anchor=north]{$d_1-b_2$};
                \filldraw (10,0) circle (1pt) node[anchor=north]{$d_2-b_2$};
            \end{tikzpicture}           
        \end{subfigure}
    \end{center}
\end{figure}

\item\label{item: 2landscape largo a sinistra} For $0=b_1\le \frac{d_1}{2}\le b_2\le \frac{d_2+b_2}{2}\le d_1\le d_2$, \Cref{proposition: properties of landscape paths} implies that the landscape paths
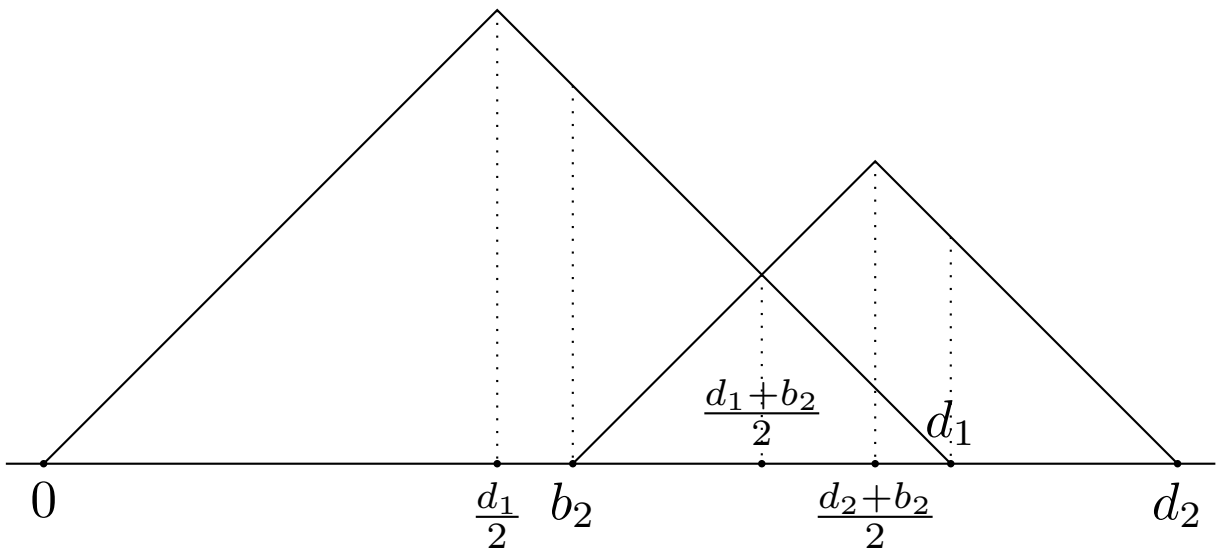
\begin{center}
\begin{tikzpicture}[scale=.5]
\draw (-0.5, 0) -- (15.5,0);
\draw (0, 0) -- (6,6) --(12,0);
\draw (7, 0) -- (11,4) --(15,0);
\draw[dotted] (7, 5) -- (7,0);
\draw[dotted] (11, 4) -- (11,0);
\draw[dotted] (6,6) -- (6,0);
\draw[dotted] (12,3) -- (12,0);
\draw[dotted] (9.5,2.5) -- (9.5,0);
\filldraw (0,0) circle (1pt) node[anchor=north]{$0$};
\filldraw (6,0) circle (1pt) node[anchor=north]{$\frac{d_1}{2}$};
\filldraw (7,0) circle (1pt) node[anchor=north]{$b_2$};
\filldraw (9.5,0) circle (1pt) node[anchor=south]{$\frac{d_1+b_2}{2}$};
\filldraw (11,0) circle (1pt) node[anchor=north]{$\frac{d_2+b_2}{2}$};
\filldraw (12,0) circle (1pt) node[anchor=south]{$d_1$};
\filldraw (15,0) circle (1pt) node[anchor=north]{$d_2$};
\end{tikzpicture}
\end{center}
are equivalent to those in case \eqref{item: 2landscape matrioska spostato a destra}, just like  case \eqref{item: 2landscape largo a destra} reduces to  case \eqref{item: 2landscape matrioska spostato a sinistra}.

\item\label{item: 2landscape foldabile} For $0=b_1\le \frac{d_1}{2}\le b_2\le d_1\le \frac{d_2+b_2}{2}\le d_2$, \Cref{proposition: properties of landscape paths}\eqref{item: landscape treelike} implies that the landscape path
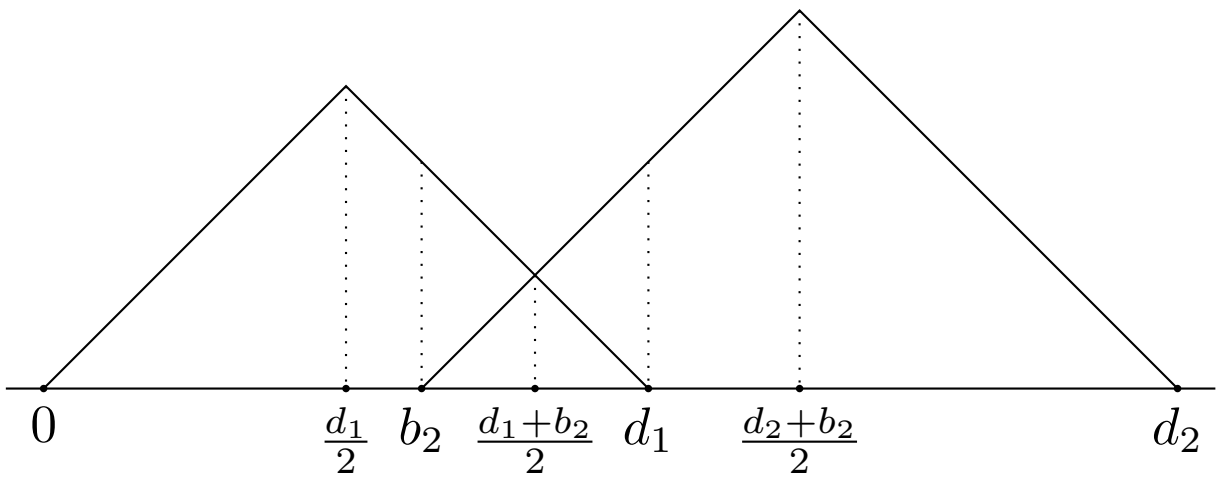
\begin{center}
\begin{tikzpicture}[scale=.5]
\draw (-0.5, 0) -- (15.5,0);
\draw (0, 0) -- (4,4) --(8,0);
\draw (5, 0) -- (10,5) --(15,0);
\draw[dotted] (4, 4) -- (4,0);
\draw[dotted] (5, 3) -- (5,0);
\draw[dotted] (8, 3) -- (8,0);
\draw[dotted] (6.5,1.5) -- (6.5,0);
\draw[dotted] (10,5) -- (10,0);
\filldraw (0,0) circle (1pt) node[anchor=north]{$0$};
\filldraw (4,0) circle (1pt) node[anchor=north]{$\frac{d_1}{2}$};
\filldraw (5,0) circle (1pt) node[anchor=north]{$b_2$};
\filldraw (6.5,0) circle (1pt) node[anchor=north]{$\frac{d_1+b_2}{2}$};
\filldraw (10,0) circle (1pt) node[anchor=north]{$\frac{d_2+b_2}{2}$};
\filldraw (8,0) circle (1pt) node[anchor=north]{$d_1$};
\filldraw (15,0) circle (1pt) node[anchor=north]{$d_2$};
\end{tikzpicture}
\end{center}
is equivalent to the constant path $\iota_L(B)(t)=(0,0)$.
\end{enumerate}
\end{example}

\begin{remark}\label{definition: patches dei landscape}
In \Cref{remark: nested e standard non possono avere la stessa area} we observed that, once the endpoint is fixed, naive paths from different patches cannot have the same Lévy area. Unfortunately landscape paths do not have the same nice property, because all of them are loops. Consider for instance
\begin{align*}
A&=([0,11),[6,10))\mbox{ and }B=([0,10),[3,8)).
\end{align*}
Then $A$ is in patch \eqref{item: 2landscape matrioska spostato a sinistra} and $B$ in patch \eqref{item: 2landscape matrioska a sinistra}, but they have the same Lévy area 4. For this reason the argument we used for naive paths in \Cref{lemma: 2 barcode recovery from sigma 2} and \Cref{algo:recover m-barcode from naive matrix} does not work for landscape paths.
\end{remark}

\section{Landscape signature varieties}

In this section we study the maps $\sigma^{(k)}\circ\iota_L: \BBar_m \rightarrow (\mathbb R^m)^{\otimes k}$ and the geometry of the closures of their images signature varieties for every $m$ and $k$. In particular, we determine for which $m$ the map $\sigma^{(2)}\circ \iota_L$ is dominant, and study for which $k$ the closure of $\sigma^{(k)}\circ \iota_L(\BBar_2)$ is irreducible. 

\begin{definition}\label{definition: landscape signature variety}
If $m$ and $k$ are positive integers, then we define\[
\LL^\circ_{m,k}=\{\sigma^{(k)}(\iota_L(B))\mid B\in\BBar_m\}\subseteq(\R^m)^{\ot k}.
\]
The \emph{landscape signature variety} $\LL_{m,k}$ is the Zariski closure of $\LL^\circ_{m,k}$ in $(\R^m)^{\ot k}$.
\end{definition}

Just like the naive signature varieties, the landscape variety is an affine cone.
\begin{remark}\label{remark: landscape variety is affine cone}
Fix $k\in \N$. Let $B=( [b_1,d_1), \ldots , [b_m,d_m) )
\in\BBar_m$ and let $\alpha\in \RR_{\geq 0}$. If $C=( [\sqrt[k]{\alpha}\cdot b_1,\sqrt[k]{\alpha}\cdot d_1), \ldots , [\sqrt[k]{\alpha}\cdot b_m,\sqrt[k]{\alpha}\cdot d_m) )$ then $\sigma^{(k)}(\iota_L(C))=\alpha\cdot \sigma^{(k)}(\iota_L(B))$ by the Chen identity \eqref{eq: weak naif bound on the rank of a pw linear path}. In particular, $\LL_{m,k}$ is an affine cone and therefore its ideal is homogeneous.
\end{remark}

\begin{remark}\label{remark: ambient space of landscape variety}
By construction $\LL_{m,k}$ is a subvariety of $(\R^m)^{\ot k}$, but it is actually contained in a smaller linear space. As pointed out in \cite[Section 3]{AGRSS}, \[(\R^m)^{\ot k}=\bigoplus_{\lambda\vdash k} W_\lambda(\R^m)\]
is a direct sum of Thrall modules. Since landscape paths are loops by \Cref{proposition: properties of landscape paths}, the parametrization \cite[Definition 2.4]{AGRSS} -- see also -- \cite[Definition 7.20]{friz} shows that
\[\LL^\circ_{m,k}\subseteq\bigoplus_\lambda W_\lambda(\R^m),
\]
where $\lambda$ ranges among partitions of  $k$ in which 1 does not appear. 
\end{remark}

\begin{remark}\label{remark: the loop variety is toric}It is interesting to point out that the signature varieties of loops is a \emph{toric variety}, that is, up to a linear change of coordinates, it is the image of a monomial map. Indeed, the universal variety is toric by \cite[Remark 20]{roughveronese}. The variety of loops is the image of the monomial map defining $\U_{d,k}$, in which some of the variables are set to 0, so it is toric as well. This raises the question whether $\LL_{m,k}$, which is a proper subvariety of the signature variety of loops, is toric. We applied to $\LL_{2,4}$ the change of variables from \cite[Example 21]{roughveronese} that shows that $\U_{2,4}$ is toric, but it does not turn the ideal of $\LL_{2,4}$ into a binomial ideal (see \Cref{example: L24 non e' torica}).
\end{remark}

According to \Cref{remark: ambient space of landscape variety}, for $k=2$ the landscape signature variety is contained in $W_{(2)}(\R^m)=\wedge^2\R^m$. 
In the next proposition we 
characterize values of $m$ for which $\sigma^{(2)}\circ\iota_L$ is surjective.
\begin{proposition}\label{proposition: landscape embedding is not surjective}
$\LL_{2,2}^\circ=\wedge^2
\R^2
$. If $m\in\{3, 4\}$, then $\LL_{m,2}=\wedge^2
\R^{m}
$. If $m\ge 5$, then $\dim(\LL_{m,2})<\dim(\wedge^2
\R^{m})$.
\begin{proof}
Let $m=2$ and let
\[
M=\begin{pmatrix}
0 & a\\ -a & 0
\end{pmatrix}\in\wedge^2\R^2.
\]
If $a\ge 0$, then  call $r=\sqrt{a}$ and consider the barcode $B=([0,4r),[0,2r))$. The associated landscape and corresponding path are
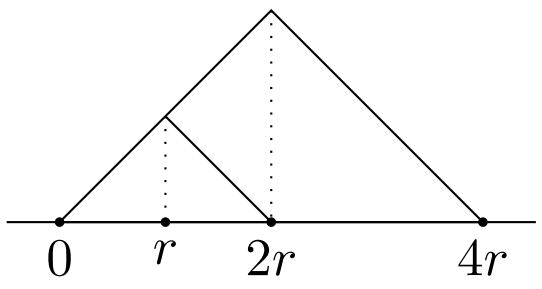
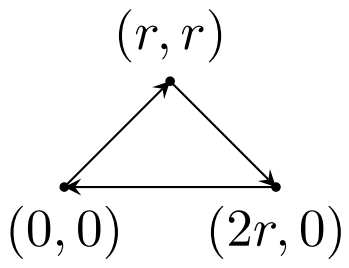
\begin{figure}[H]
    \centering
        \begin{subfigure}[l]{0.45\linewidth}
            \centering
\begin{tikzpicture}[scale=0.7]
\draw (-0.5, 0) -- (4.5,0);
\draw (0, 0) -- (4,0) --(2,2)--(0,0);
\draw (2, 0) -- (1,1);
\draw[dotted] (2, 2) -- (2,0);
\draw[dotted] (1, 1) -- (1,0);
\filldraw (0,0) circle (1pt) node[anchor=north]{$0$};
\filldraw (2,0) circle (1pt) node[anchor=north]{$2r$};
\filldraw (1,0) circle (1pt) node[anchor=north]{$r$};
\filldraw (4,0) circle (1pt) node[anchor=north]{$4r$};
\end{tikzpicture}
\end{subfigure}
\hfill
\begin{subfigure}[r]{0.45\linewidth}
\centering
\begin{tikzpicture}[scale=0.7]
\draw[stealth-] (0, 0) -- (2,0);
\draw[stealth-] (2,0)--(1,1);
\draw[stealth-] (1,1)--(0,0);
\filldraw (0,0) circle (1pt) node[anchor=north]{$(0,0)$};
\filldraw (2,0) circle (1pt) node[anchor=north]{$(2r,0)$};
\filldraw (1,1) circle (1pt) node[anchor=south]{$(r,r)$};
\end{tikzpicture}
\end{subfigure}
\end{figure}
The path has Lévy area $\frac12\cdot 2r\cdot r=a$. Hence $\sigma^{(2)}(\iota_N(B))=M$. If instead $a\le 0$, then set $r=\sqrt{-a}$ and consider the barcode $\{[0,4r),[2r,4r)\}$, giving the landscape path $\overleftarrow{\iota_L(B)}$, 
whose Lévy area is the same as the one of $\iota_L(B)$, with the opposite sign. For $m\in\{3,4\}$ we check our claim in \Cref{example: signature 3x3 for landscapes} and \Cref{example: signature 4x4 for landscapes}. If $m\ge 5$, then $\dim(\BBar_2)=2m\le \binom{m}{2}=\dim(\wedge^2\R^{m})$. 
Since the dimension of the fiber is at least 1 by \Cref{proposition: properties of landscape paths}(1), the map cannot be dominant.
\end{proof}
\end{proposition}

Now we move to study $\LL_{2,k}$ for $k\ge 2$. We aim to compute the number of its irreducible components and their dimensions. By \Cref{proposition: landscape embedding is not surjective}, $\LL_{2,2}^\circ=\LL_{2,2}=\wedge^2(\R^2)$ is an affine line. In \Cref{example L23} we check that $\LL_{2,3}=W_{(3)}(\R^2)=\Lie^3(\R^2)$ is an affine plane. For higher values of $k$, our software experiments suggest that $\LL_{2,k}$ is irreducible of dimension 3
. We are able to prove it for infinitely many values of $k$.
Recall the rational map \eqref{eq: rational map from k-universal to k-h universal} and consider its restriction to the subset
\[ \mathcal{L}_{2,k,h}^\circ = \{ (\sigma^{k}(\iota_L(B)), \sigma^{h}(\iota_L(B))) \mid B \in \BBar_2 \} \subseteq \LL_{2,k}\times \LL_{2,h} . \]
In particular, we get the rational map
\begin{equation}\label{equation: phi per i landscape} 
\phi_{k,h}: \LL_{2,k,h}^\circ \dashrightarrow \LL_{2,k-h}^\circ .
\end{equation}

\begin{theorem}\label{proposition: risultati landscape variety m=2}
If $k\ge 4$, then $\LL_{2,k}$ is irreducible of dimension at most 3.
If $k$ is a multiple of 2, 3 or 5, then 
$\dim(\LL_{2,k})=3$.
\end{theorem}
\begin{proof}
In \Cref{example: area formula for landscape} we observed that $\LL_{2,k}$ is the closure of the image of patches \eqref{item: 2landscape matrioska a sinistra} and \eqref{item: 2landscape matrioska a destra}. The image of the patch \eqref{item: 2landscape matrioska a sinistra} under $\iota_L$ is a set of piecewise linear paths with 5 steps in $\R^2$. Thanks to \Cref{example: area formula for landscape}\eqref{item: 2landscape matrioska a sinistra}, its closure is the kernel of the linear map
\begin{align*}
\begin{bmatrix}
0&d_1&b_2&d_2
\end{bmatrix}\mapsto\begin{bmatrix}
b_2 &\frac{d_2-b_2}{2}&\frac{d_1-d_2-b_2}{2} &\frac{d_1}{2}-d_2& d_2-d_1\\
0 & \frac{d_2-b_2}{2} &-\frac{d_1-d_2-b_2}{2}&\frac{d_1}{2}-d_2& 0
\end{bmatrix}.
\end{align*}
In the same way
the closure of the image of patch \eqref{item: 2landscape matrioska a destra} in $(\R^2)^{\times 5}$ is the kernel of
\begin{align*}
\begin{bmatrix}
0&d_1&b_2&d_2
\end{bmatrix}\mapsto\begin{bmatrix}
b_2 &\frac{d_1}{2}-b_2&\frac{d_1-d_2-b_2}{2} &\frac{b_2-d_2}{2}& d_2-d_1\\
0 & \frac{d_1}{2}-b_2 &-\frac{d_1-d_2-b_2}{2}&\frac{b_2-d_2}{2}& 0
\end{bmatrix}.
\end{align*}
A direct check shows that these two kernels are the same. This implies that $\LL_{2,k}$ is the closure of the image of patch \eqref{item: 2landscape matrioska a sinistra}, therefore it is irreducible. If we call $$\Bbar^0_2=\{([b_1,d_1),[b_2,d_2))\in\Bbar_2\mid b_1=0\},$$
then $\dim(\LL_{2,k})\le \dim(\Bbar^0_2)=3$.
Now consider the last statement and assume that there exists $h\in\{2,3,5\}$ such that $h\mid k$. We argue by induction on $k$. In \Cref{example L24} we check that that the statement holds for $k\in\{4,5,6\}$. Let $k\ge 7$ and fix a barcode $B\in\Bbar_2^0$ in patch \eqref{item: 2landscape matrioska a sinistra}. By hypothesis $k=nh$ is a multiple of $h$, so up to a sign we can reconstruct $\sigma^{(h)}(\iota_L(B))$ from $\sigma^{(k)}(\iota_L(B))$. Indeed, if we call $I$ the multi-index $i_1,\dots,i_h$, then the shuffle identity \eqref{equation: shuffle identity} guarantees that
\[
\sigma
(\iota_L(B))_I^n=\sigma
(\iota_L(B))_{I\shuffle I\shuffle \dots\shuffle I}\Rightarrow \sigma(\iota_L(B))_{I}=\sqrt[n]{\sigma
(\iota_L(B))_{I\shuffle I\shuffle \dots\shuffle I}}
\]
up to a sign. Now, consider the rational map $\phi_{k,h}$ in \eqref{equation: phi per i landscape} and define 
\[ F^{(k)}_B=\{\mbox{barcodes $A\in\Bbar_2^0$ in patch \eqref{item: 2landscape matrioska a sinistra}}\mid \sigma^{(k)}(\iota_L(A))=\sigma^{(k)}(\iota_L(B))\} .\] 
If $A\in F^{(k)}_B$, then up to a sign
\begin{align*}
\sigma^{(k)}(\iota_L(A))=\sigma^{(k)}(\iota_L(B))&\Rightarrow \sigma^{(h)}(\iota_L(A))=\sigma^{(h)}(\iota_L(B))
\\
&\Rightarrow \phi_{k,h}(\sigma^{(k)}(\iota_L(A)),\sigma^{(h)}(\iota_L(A)))=\phi_{k,h}(\sigma^{(k)}(\iota_L(B)),\sigma^{(h)}(\iota_L(B)))\\&\Rightarrow\sigma^{(k-h)}(\iota_L(A))=\sigma^{(k-h)}(\iota_L(B))
.\end{align*}
Hence $\dim(F^{(k)}_B)\le \dim(F^{(k-h)}_B)$. Combining this with the upper bound we have proven previously, this implies that $$3\ge \dim(\LL_{2,k})=\dim(\Bbar_2^0)-\dim(F^{(k)}_B)\ge\dim(\Bbar_2^0)-\dim(F^{(k-h)}_B)=\dim(\LL_{2,k-h})=3$$ by induction hypothesis. 
\end{proof}

\section{Envelope persistence paths}

Our next goal is to consider the envelope persistence map and study the resulting paths and signature varieties. First we determine basic properties of envelope paths, and then we determine their Lévy area and some relevant entries of their third signature.

In \Cref{proposition: properties of naive paths,proposition: properties of landscape paths} we observed that for the naive and landscape maps the order of the intervals of the barcode is not important. For the envelope map, the order of the intervals in the barcode matters, and different orderings define different paths. Therefore, we focus on a fixed ordering.

\begin{definition}\label{definition: ordered barcode}
A barcode $B=([b_1,d_1),\dots,[b_m,d_m))\in \BBar_m$ is \emph{ordered} if
\begin{itemize}
\item $d_i-b_i\ge d_{i+1}-b_{i+1}$ for every $i\in\{1,\dots,m-1\}$ and
\item $b_i\le b_j$ for every $i,j\in\{1,\dots,m\}$ such that $d_i-b_i= d_j-b_j$.
\end{itemize}
We denote by 
$\ordbar_m=
\{
B\in\Bbar_m\mid B
\mbox{ is ordered}
\}
$. It is a Zariski-dense semi-algebraic  subset of $\Bbar_m$. In particular it is irreducible and it has full dimension $2m$.
\end{definition}

Envelope persistence paths are defined in \cite[Section 3.2]{CNO2020}. Here we use the following equivalent definition.

\begin{definition}\label{definition: envelope}
Let $B=([b_1,d_1),\dots,[b_m,d_m))\in \BBar_m$ be an ordered barcode. Let $X_1,\dots,X_m:[0,1]\to\R^2$ be segments defined by
  $$
X_1(t)=t\begin{bmatrix}
    b_1\\
    d_1
\end{bmatrix}\mbox{ and } X_i(t)=t\begin{bmatrix}
    b_i-b_{i-1}\\
    d_i-d_{i-1}
\end{bmatrix} \mbox{ for every }i\in\{2,\dots,m\}.
$$
The \emph{envelope path} $\iota_E(B):[0,m]\to\R^2$ associated to $B$ is the concatenation $X_1\sqcup \dots \sqcup X_m$. In other words it is the piecewise linear path in $\R^2$ joining the sequence of points $(0,0),(b_1,d_1),\dots, (b_m,d_m)$. 
\end{definition}

\begin{remark}  
By \Cref{definition: envelope}, the fact that $B$ is  ordered implies that, for every $i\in\{1,\dots,m-1\}$, the distance between the line of equation $x=y$ and the point $(b_{i+1},d_{i+1})$ is smaller that than the distance between the line and $(b_{i},d_{i})$. 

\end{remark}

Let us underline a few basic properties of envelope persistence paths. 
\begin{proposition}\label{proposition: properties of envelope paths}
Let $B=([b_1,d_1),\dots,[b_m,d_m))\in \ordbar_m$.
\begin{enumerate}

\item\label{item: envelope translation} 
Envelope paths are not invariant under translation of intervals. 

\item\label{item: envelope permutation}
Envelope paths are not invariant under permutation of intervals.

\item\label{item: envelope values loop treelike}
$\iota_E(B)$ has values in $\mathbb R^2$ 
 and is not a loop.
\item\label{item: envelope tree-like} For every $i\in\{1,\dots,m\}$ let $B_i\in\ordbar_{m-1}$ be the barcode obtained from $B$ by discarding the $i$-th interval. 
If $\iota_E(B)$ has a tree-like excursion, then either $(b_2,d_2)$ is a point of the segment joining $(0,0)$ and $(b_1,d_1)$, in which case $\iota_E(B)$ is tree-like equivalent to $\iota_E(B_1)$, or there exists $i\in\{2,\dots,m-1\}$ such that $(b_{i+1},d_{i+1})$ is a point of the segment joining $(b_{i-1},d_{i-1})$ and $(b_i,d_i)$, in which case $\iota_E(B)$ is tree-like equivalent to $\iota_E(B_i)$. 

\item\label{item: envelop number steps}
$\iota_E(B)$ is piecewise linear with at most $m$ steps.
\item\label{item: envelope inverse concatenation}
Envelope paths are not closed under inversion and concatenation of paths.

\end{enumerate}
\end{proposition}
\begin{proof}

(\Cref{item: envelope translation,item: envelope permutation,item: envelope values loop treelike,item: envelope tree-like,item: envelop number steps}) These statements follow directly from \Cref{definition: envelope}.

(\Cref{item: envelope inverse concatenation})
The inverse 
of an envelope persistence path may well join points further and further from the line of equation $x=y$, therefore cannot be the envelope path of an ordered barcode.
To check concatenation, consider the ordered barcode $B=([0,4),[1,3))$: then $\iota_E(B)\sqcup\iota_E(B)$ is a piecewise linear path, but it does not join the points in decreasing order of distance from the line $x=y$.\qedhere
\end{proof}

Similarly to \Cref{lemma:area formulas} and \Cref{example: area formula for landscape}, we compute a formula for the Lévy area.
\begin{lemma}\label{lemma: area formula for envelope}
If $B=([b_1,d_1),\dots,[b_m,d_m))$ is an ordered barcode, then the Lévy area of $\iota_E(B)$ is
\begin{align*}
\frac12(\sigma^{(2)}(\iota_E(B))_{1,2}-\sigma^{(2)}(\iota_E(B))_{2,1})=\frac12\sum_{i=1}^{m-1}(b_id_{i+1}-b_{i+1}d_i).
\end{align*}
\begin{proof} First assume that $m=2$ and consider the points $P=(0,0)$, $Q=(b_1,d_1)$ and $R=(b_2,d_2)$. 
The path $\iota_E(B)$ is the concatenation of the segments $PQ$ and $QR$, so its Lévy area is the area of the triangle $PQR$
. By Gauss' area formula, this equals $\frac12(b_1d_2-b_2d_1)$,
so our statement holds for $m=2$. Now assume that $m\ge 3$. For every $i\in\{1,\dots,m-1\}$ let $B_i=([b_i,d_i),[b_{i+1},d_{i+1}))\in\ordbar_2$ and observe that  the Lévy area of $\iota_E(B)$ is the sum of the Lévy areas of $\iota_E(B_i)$. Since each of the $B_i$ is a barcode with two intervals, we can use the formula we proved for $m=2$ to conclude that
\begin{align*}
\frac12(\sigma^{(2)}(\iota_E(B))_{1,2}-\sigma^{(2)}(\iota_E(B))_{2,1})&=\frac12\sum_{i=1}^{m-1}(\sigma^{(2)}(\iota_E(B_i))_{1,2}-\sigma^{(2)}(\iota_E(B_i))_{2,1})=\frac12\sum_{i=1}^{m-1}(b_id_{i+1}-b_{i+1}d_i).\qedhere
\end{align*}
\end{proof}
\end{lemma}

\begin{lemma}\label{lemma: envelope terza signture entrata 112}
Let $B=([b_1,d_1),\dots,[b_m,d_m))$ be an ordered $m$-barcode.
Then
\begin{align*}
6\sigma^{(3)}(\iota_E(B))_{1,1,2} & = b_m^2d_m+\sum_{i=1}^{m-1} (b_id_{i+1}-b_{i+1}d_i)(b_i+b_{i+1}) \\
6\sigma^{(3)}(\iota_E(B))_{1,2,2} & =b_md_m^2+\sum_{i=1}^{m-1} (3d_m-d_i-d_{i+1})(b_id_{i+1}-b_{i+1}d_i).
\end{align*}

\end{lemma}
\begin{proof}
We prove the first statement, as the proof for the second one is analogous. We argue by induction on $m\geq 2$. For $m=2$ we explicitely compute the formula in \Cref{example: envelope 112 e 122}, so we assume that $m\geq 3$. The path associated to $B$ via the envelope map is the piecewise linear path $\iota_E(B)=X_1\sqcup \cdots \sqcup X_m$ where $X_1=\begin{bmatrix}
        b_1& d_1
    \end{bmatrix}^T$ and $X_i=\begin{bmatrix}
        b_{i}-b_{i-1}& d_{i}-d_{i-1}
    \end{bmatrix}^T$ for $i=2,\dots,m$. The Chen identity applied to the concatenation of $Y=X_1\sqcup \cdots \sqcup X_{m-1}$ and $X_m$ gives  $\sigma(Y\sqcup X_m)=\sigma(Y)\otimes \sigma(X_m)$, hence 
    \begin{align*}
      \sigma^{(3)}(\iota_E(B))&=\sigma^{(3)}(Y)+\sigma^{(2)}(Y)\otimes \sigma^{(1)}(X_m)+\sigma^{(1)}(Y)\otimes \sigma^{(2)}(X_m)+\sigma^{(3)}(X_m).
    \end{align*}
By the inductive assumption $6\sigma^{(3)}(\iota_E(B))_{1,1,2}$ equals
\begin{align*}
6&(\sigma^{(3)}(Y)_{1,1,2}+\sigma^{(2)}(Y)_{1,1}\sigma^{(1)}(X_m)_2+\sigma^{(1)}(Y)_{1}\sigma^{(2)}(X_m)_{1,2}+\sigma^{(3)}(X_m)_{1,1,2})\\
=&b_{m-1}^2d_{m-1}+\sum_{i=1}^{m-2} (b_id_{i+1}-b_{i+1}d_i)(b_i+b_{i+1})+3b_{m-1}^2(d_m-d_{m-1})\\
&+3b_{m-1}(b_m-b_{m-1})(d_m-d_{m-1})+(b_m-b_{m-1})^2(d_m-d_{m-1})\\=&\sum_{i=1}^{m-2} (b_id_{i+1}-b_{i+1}d_i)(b_i+b_{i+1})+b_{m-1}^2d_{m-1}+3b_{m-1}^2d_m-3b_{m-1}^2d_{m-1}\\
&+3b_{m-1}b_md_m-3b_{m-1}b_md_{m-1}-3b_{m-1}^2d_m+3b_{m-1}^2d_{m-1}\\
&+b_m^2d_m-2b_mb_{m-1}d_m+b_{m-1}^2d_m-b_m^2d_{m-1}+2b_mb_{m-1}d_{m-1}-b_{m-1}^2d_{m-1}\\=&b_m^2d_m+\sum_{i=1}^{m-2} (b_id_{i+1}-b_{i+1}d_i)(b_i+b_{i+1})+b_{m-1}b_md_m-b_{m-1}b_md_{m-1}+b_{m-1}^2d_m-b_m^2d_{m-1}\\=&b_m^2d_m+\sum_{i=1}^{m-2} (b_id_{i+1}-b_{i+1}d_i)(b_i+b_{i+1})+(b_{m-1}d_m-b_md_{m-1})(b_{m-1}+b_m)\\=&b_m^2d_m+\sum_{i=1}^{m-1} (b_id_{i+1}-b_{i+1}d_i)(b_i+b_{i+1}).\qedhere
\end{align*}
\end{proof}

\section{Envelope signature varieties}\label{section envelope signature varieties}

Like we did for landscape and naive paths, we define the signature variety of envelope paths.
\begin{definition}\label{definition: envelope signature variety}
If $m$ and $k$ are positive integers, then we define\[\EE^\circ_{m,k}=\{\sigma^{(k)}(\iota_E(B))\mid B\in\ordbar_m\}\subseteq(\R^2)^{\ot k}.\]
The \emph{envelope signature variety} $\EE_{m,k}$ is the Zariski closure of $\EE^\circ_{m,k}$ in $(\R^2)^{\ot k}$.
\end{definition}

\begin{remark}\label{remark: envelope e' pwl}
 If we parametrize by $\R^{2m}$ the set of all piecewise linear paths in $\R^2$ with at most $m$ steps, then $\ordbar_m$ is a dense semi-algebraic  subset of $\R^{2m}$, because it is only defined by the inequalities imposed by the fact that the barcode is ordered. This means that, while not every piecewise linear path in the plane is an envelope path, when we take the closure we obtain $\EE_{m,k}={\rm{Pwl}}_{2,k,m}$. In particular   the envelope variety is irreducible and, similarly to the other persistence signature varieties, it is an affine cone.
Its dimension is conjectured to be $\min\{2m,\dim(\U_{2,k})\}$ in \cite[Conjecture 6.10]{AFS19}.    
\end{remark}

\begin{remark}\label{remark: AFS 612 is wroooong}
    In \cite[Conjecture 6.12]{AFS19}, the authors further conjecture that the signature map $\sigma^{(k)}:\R^{2m}\to {\rm{Pwl}}_{2,k,m}\subseteq (\R^2)^{\otimes k}$ is birational, namely the general element of ${\rm{Pwl}}_{2,k,m}$ has exactly one preimage. However, \Cref{them: concatenation theorem} implies that, if $X=X_1\sqcup \dots \sqcup X_m$ is a piecewise linear path and $-X=-X_1\sqcup \dots \sqcup-X_m$ is its symmetric with respect to $(0,0)$, then $\sigma^{(k)}(X)=\sigma^{(k)}(-X)$ whenever $k$ is even. In the notation of \cite[Section 2.2]{AFS19}, this means that ${\rm{Pwl}}_{d,k,m}$ is not rationally identifiable when $k$ is even, so \cite[Proposition 6.15 and Corollary 6.17]{AFS19} are not true for even $k$. However, it is algebraically identifiable. The generic fiber over $\R$ consists of 1 point if $k$ is odd and of 2 points if $k$ is even.
\end{remark}
This motivates us to focus not on the dimension of the signature variety, as we did for naive and landscape paths, but rather on the fibers of $\sigma^{(k)}\circ\iota_E:\ordbar_m\to \EE_{m,k}^\circ\subseteq (\R^2)^{\ot k}$. In the case $k=2$ of matrices, by \cite[Theorem 3.4]{AFS19} we know that $\EE_{m,2}={\rm{Pwl}}_{2,2,m}=\U_{2,2}$. Let us compute the fibers of the parameterization. 

\begin{proposition}\label{proposition: envelope matrix signature variety}
Let $m$ be a positive integer.
\begin{enumerate}
\item If $A=([a_1,c_1),\dots,[a_m,c_m))$ and $B=([b_1,d_1),\dots,[b_m,d_m))$ are two ordered barcodes, then $\sigma^{(2)}(\iota_E(A))=\sigma^{(2)}(\iota_E(B))$ if and only if \begin{equation}
    \label{equation: envelope condition for the same signature matrix}(a_m^2,a_mc_m,c_m^2)=(b_m^2,b_md_m,d_m^2)\mbox{ and } \sum_{i=1}^{m-1}(a_ic_{i+1}-a_{i+1}c_i)=\sum_{i=1}^{m-1}(b_id_{i+1}-b_{i+1}d_i).
\end{equation}
\item Each fiber of $\sigma^{(2)}\circ\iota_E:\ordbar_m\to (\R^2)^{\ot 2}$ has two irreducible components of codimension 3.
\end{enumerate}
\begin{proof}
If we regard the space of $2\times 2$ matrices as the direct sum of symmetric and skew-symmetric part, then \Cref{lemma: area formula for envelope} implies that $\sigma^{(2)}\circ\iota_E:\ordbar_m\to(\R^2)^{\ot 2}\cong\Sym^2(\R^2)\oplus\wedge^2(\R^2)$ maps $([b_1,d_1),\dots,[b_m,d_m))$ to 
\[
\frac12\begin{bmatrix}
b_m^2& b_md_m\\b_md_m&d_m^2
\end{bmatrix}+\frac12\begin{bmatrix}
0& \sum_{i=1}^{m-1}(b_id_{i+1}-b_{i+1}d_i)\\-\sum_{i=1}^{m-1}(b_id_{i+1}-b_{i+1}d_i)&0
\end{bmatrix},
\]
hence the first statement holds. Now we fix $B=([b_1,d_1),\dots,[b_m,d_m))\in\ordbar_m$ and we want to compute the fiber of $\sigma^{(2)}\circ\iota_E$ over $\sigma^{(2)}(\iota_E(B))$. If $A=([a_1,c_1),\dots,[a_m,c_m))$ belongs to this fiber, then \eqref{equation: envelope condition for the same signature matrix} holds and so
\begin{align*}
    \begin{cases}
a_m^2=b_m^2\\c_m^2=d_m^2\\a_mc_m=b_md_m\\\sum_{i=1}^{m-1}(a_ic_{i+1}-a_{i+1}c_i)=\sum_{i=1}^{m-1}(b_id_{i+1}-b_{i+1}d_i).
\end{cases}
\end{align*}
The first three equations imply that either
\[\begin{cases}
a_m=b_m\\c_m=d_m\\\sum_{i=1}^{m-1}(a_ic_{i+1}-a_{i+1}c_i)=\sum_{i=1}^{m-1}(b_id_{i+1}-b_{i+1}d_i)\end{cases}\]
or
\[\begin{cases}
a_m=-b_m\\c_m=-d_m\\\sum_{i=1}^{m-1}(a_ic_{i+1}-a_{i+1}c_i)=\sum_{i=1}^{m-1}(b_id_{i+1}-b_{i+1}d_i).\end{cases}
\]
The first subset of the fiber is contained in the  the affine linear subspace of $\ordbar_m$ given by $a_m-b_m=c_m-d_m=0$. Inside that linear subspace it is defined by one equation. This equation is linear if $m=2$ and it is an irreducible quadric if $m\ge 3$. In either case, it is a nonempty irreducible $(m-3)$-dimensional subset of $\ordbar_m$.
The same holds for the second component, so the second statement holds. 
\end{proof}
\end{proposition}

\begin{example}\label{example: envelope 2-barcodes}\label{remark: envelope symmetric path has the same even signatures}
We illustrate \Cref{proposition: envelope matrix signature variety} for $m=2$. If we fix $B=([b_1,d_1),[b_2,d_2))\in\ordbar_2$, then the fiber over $\sigma^{(2)}(\iota_E(B))$ is the union of
\begin{align*}
&\{([a_1,c_1),[b_2,d_2))\in\ordbar_2\mid a_1d_2-b_2c_1=b_1d_2-b_2d_1\}\mbox{ and }\\
&\{([a_1,c_1),[-b_2,-d_2))\in\ordbar_2\mid -a_1d_2+b_2c_1=b_1d_2-b_2d_1\}.
\end{align*}
Each of them is defined by three linear equations in the variables $a_1,c_1, a_2,c_2$. Since our definition of barcode implies that $b_2$ and $d_2$ cannot both vanish, the three linear equations
\[a_2-b_2=c_2-d_2=a_1d_2-b_2c_1-b_1d_2+b_2d_1=0\]
are linearly independent. Hence the first component is the intersection of $\ordbar_2$ with a line and therefore it is irreducible. The same holds for the second component. The two components have a simple geometric interpretation. Indeed you get a first component by fixing the endpoint $(b_2,d_2)$ and letting $(b_1,d_1)$ move on the line parallel to $d_2x=b_2y$, provided that the barcode remains ordered. As for the second component, consider the barcode $([-b_1,-d_1),[-b_2,-d_2))$. This may fail to be ordered, but we can still fix $(-b_2,-d_2)$ and let $(-b_1,-d_1)$ move along the line parallel to $d_2x=b_2y$ in such a way that the barcode becomes ordered. All barcodes obtained in this way have the same first and second signature as $B$ and form the second component of its fiber. Hence the two components of the fiber are two parallel semi-lines.
\end{example}

\Cref{proposition: envelope matrix signature variety} tells us that $\sigma^{(2)}\circ\iota_E$ has large fibers. In order to find an injective signature map, we turn to higher-order signatures. In the next example we check injectivity for $m=2$ and $k=3$.
\begin{example}\label{example: envelope m=2 k=3 iniettiva}
Let $A=([a_1,c_1),[a_2,c_2))$ and  $B=([b_1,d_1),[b_2,d_2))$ be ordered barcodes such that $\sigma^{(3)}(\iota_E(A))=\sigma^{(3)}(\iota_E(B))$. \Cref{lemma: area formula for envelope,lemma: envelope terza signture entrata 112} imply that 
\[
\begin{cases}
a_2=b_2\\c_2=d_2\\
b_1d_2-b_2d_1=a_1c_2-a_2c_1\\-b_{1}b_{2}d_{1}-b_{2}^{2}d_{1}+b_{1}^{2}d_{2}+b_{1}b_{2}d_{2}+b_{2}^{2}d_{2}=-a_1a_2c_{1}-a_{2}^{2}c_{1}+a_{1}^{2}c_{2}+a_{1}a_{2}c_{2}+a_{2}^{2}c_{2}\\b_{2}d_{1}^{2}-b_{1}d_{1}d_{2}-2b_{2}d_{1}d_{2}+2b_{1}d_{2}^{2}+b_{2}d_{2}^{2}=a_{2}c_{1}^{2}-a_{1}c_{1}c_{2}-2a_{2}c_{1}c_{2}+2a_{1}c_{2}^{2}+a_{2}c_{2}^{2}.
\end{cases}\]
Since $a_2=b_2$ and $c_2=d_2$ we substitute $a_2^2c_2=b_2^2d_2$ in the fourth equation we obtain
\begin{align*}
&-b_{1}b_{2}d_{1}-b_{2}^{2}d_{1}+b_{1}^{2}d_{2}+b_{1}b_{2}d_{2}=
-a_{1}a_{2}c_{1}-a_{2}^{2}c_{1}+a_{1}^{2}c_{2}+a_{1}a_{2}c_{2}\\
&\Rightarrow (b_1+b_2)(b_1d_2-b_2d_1)=(a_1+a_2)(a_1c_2-a_2c_1).
\end{align*}
Let us look at the third equation, which tells us that $\iota_E(A)$ and $\iota_E(B)$ have the same Lévy area. There are two possibilities. If $b_1d_2-b_2d_1=a_1c_2-a_2c_1=0$, then  both $\iota_E(B)$ and $\iota_E(A)$ are piecewise linear paths with two steps and zero Lévy area, so they are both tree-like equivalent to a segment. But by \Cref{definition: envelope} both $\iota_E(A)$ and $\iota_E(B)$ start at $(0,0)$ and finish at $(b_2,d_2)=(a_2,c_2)$, hence they are equivalent to the same segment. In this case the fiber of $\sigma^{(3)}\circ\iota_E$ over $\sigma^{(3)}(\iota_E(B))$ is the semi-line
\begin{equation}\label{equation: semi-line}
\{([a_1,c_1),[b_2,d_2))\in\ordbar_2\mid c_1b_2=a_1d_2\}=\{([\lambda b_2,\lambda d_2),[b_2,d_2))\mid \lambda\ge 1\}.
\end{equation}
If instead $b_1d_2-b_2d_1=a_1c_2-a_2c_1\neq 0$, then we obtain
\begin{align*}
b_1+b_2=a_1+a_2
&\Rightarrow a_1=b_1&\mbox{thanks to the first equation} \ \\
&\Rightarrow b_2d_1=a_2c_1&\mbox{thanks to the third equation} \\
&\Rightarrow b_2d_1=b_2c_1&\mbox{thanks to the first equation.}
\end{align*}
If $b_2\neq 0$, then $c_1=d_1$ and we are done. If $b_2=a_2=0$, then $d_2=c_2\neq 0$ and our previous assumption $0\neq b_1d_2-b_2d_1=a_1c_2-a_2c_1$ implies that $0\neq b_1=a_1$. The fifth equation gives
\begin{align*}
-b_{1}d_{1}d_{2}+2b_{1}d_{2}^{2}=-a_{1}c_{1}c_{2}+2a_{1}c_{2}^{2}\Rightarrow b_{1}d_{1}d_{2}=a_{1}c_{1}c_{2}\Rightarrow b_{1}d_{1}=a_{1}c_{1}\Rightarrow d_{1}=c_{1}.
\end{align*}
\end{example}

Now we extend the injectivity result from \Cref{example: envelope m=2 k=3 iniettiva} to every value of $k$. To this purpose, we recall the rational map \eqref{eq: rational map from k-universal to k-h universal} and consider its restriction to the subset
\[ \EE_{m,k,h}^\circ = \{(\sigma^{(k)}(\iota_E(B)), \sigma^{(h)}(\iota_E(B))) \mid B \in \BBar_m\} \subseteq \EE_{m,k}^\circ \times \EE_{m,h}^\circ .\]
For $h=1$ we get the rational map
\begin{equation}\label{eq: phi per gli envelope}
    \phi_{k,1}: \EE_{m,k,1}^\circ \to
    \EE_{m,k-1}^\circ.
\end{equation}
From \Cref{proposition: properties of envelope paths} we know that envelope paths are not loops, hence such map is actually everywhere well-defined.

\begin{proposition}\label{corollary: injectivity and dimensnion of envelope variety for m=2} Let $B\in\ordbar_2$ and $k\ge 3$. 
\begin{enumerate}
\item If $\iota_E(B)$ is tree-like equivalent to a segment, then the fiber of $\sigma^{(k)}\circ\iota_E$ over $\sigma^{(k)}(\iota_E(B))$ is a semi-line.
\item If $\iota_E(B)$ is not tree-like equivalent to a segment, then the fiber of $\sigma^{(k)}\circ\iota_E$ over $\sigma^{(k)}(\iota_E(B))$ consist only of the point $B$.
\end{enumerate}


\begin{proof}
Let $A\in\ordbar_2$ such that $\sigma^{(k)}(\iota_E(A))=\sigma^{(k)}(\iota_E(B))$. We apply the procedure illustrated in \cite[Section 6.1]{AFS19} to recover their lower-order signatures: indeed, 
by \Cref{remark: dalla k-signature alla k-1-signature}
$$\sigma(\iota_E(B))_i^k=\sigma(\iota_E(B))_{i\shuffle i\shuffle\dots\shuffle i}=k!\sigma(\iota_E(B))_{ii\dots i}\Rightarrow \sigma(\iota_E(B))_i=\sqrt[k]{
k!\sigma(\iota_E(B))_{ii\dots i}}.$$
If $k$ is odd, since $\sigma^{(k)}(\iota_E(A))=\sigma^{(k)}(\iota_E(B))$, we obtain that $\sigma^{(1)}(\iota_E(A))=\sigma^{(1)}(\iota_E(B))$. 
By applying the map $\phi_{k,1}$ in \eqref{eq: phi per gli envelope}, we can uniquely recover $\sigma^{(k-1)}(\iota_E(A))$ from $\sigma^{(1)}(\iota_E(A))$ and $\sigma^{(k)}(\iota_E(A))$. By proceeding in this way we obtain $\sigma^{(3)}(\iota_E(A))=\sigma^{(3)}(\iota_E(B))$ when $k$ is odd
. If $k$ is even, then $\sigma^{(k)}(\iota_E(A))=\sigma^{(k)}(\iota_E(B))$ implies that $\sigma^{(1)}(\iota_E(A))=\pm\sigma^{(1)}(\iota_E(B))$. In the same way we get $\sigma^{(3)}(\iota_E(A))=\pm\sigma^{(3)}(\iota_E(B))$.
This means that there are exactly two piecewise linear paths with the same $k$-th signature: $\iota_E(B)$ and the path $-\iota_E(B)$, symmetric to $\iota_E(B)$ with respect to $(0,0)$. Observe that the latter is not an envelope path. Indeed, if $B=([b_1,d_1),[d_2,b_2))$ for some $b_1<d_1$ and $b_2<d_2$, then $\iota_E(B)=(b_1,d_1)\sqcup (b_2-b_1,d_2-d_1)$ and so $-\iota_E(B)=(-b_1,-d_1)\sqcup (-b_2+b_1,-d_2+d_1)$ does not come from an ordered barcode, because $-b_1>-d_1$. Hence the only possibility is that $\sigma^{(3)}(\iota_E(A))=\sigma^{(3)}(\iota_E(B))$, both when $k$ is odd and when it is even. 

Now, if $\iota_E(B)$ is not tree-like equivalent to a segment, then \Cref{example: envelope m=2 k=3 iniettiva} implies that the fiber over $\sigma^{(k)}(\iota_E(B))$ consists only of the barcode $B$. If $\iota_E(B)$ is a segment, then \Cref{example: envelope m=2 k=3 iniettiva} implies that the fiber is contained in a semi-line. But by construction all barcodes of the form \eqref{equation: semi-line} are ordered and have the same envelope path as $B$, so the fiber over $\sigma^{(k)}(\iota_E(B))$ is that semi-line.
\end{proof}
\end{proposition}

\Cref{corollary: injectivity and dimensnion of envelope variety for m=2} implies that $\EE_{2,k}^\circ$ is irreducible of dimension 4, which is consistent with \cite[Corollary 6.17]{AFS19}. Observe that, by construction ${\rm{Pwl}}_{2,k,m}\subseteq {\rm{Pwl}}_{2,k,m+1}$, implying that the dimension increases as $m$ increases and $k$ is fixed.  On the other hand, in \Cref{corollary: injectivity and dimensnion of envelope variety for m=2} we relied on the knowledge of $\dim(\EE_{2,3})$ to compute $\dim(\EE_{2,k})$. We want to give a more general result to compare $\dim({\rm{Pwl}}_{2,k,m})$ and ${\dim(\rm{Pwl}}_{2,k+1,m})$.

\begin{remark}
The argument in the proof of \Cref{corollary: injectivity and dimensnion of envelope variety for m=2} works for every $m$: if there exists $k_0\in\N$ such that $\sigma^{(k_0)}:\ordbar_m\to(\R^2)^{\ot k_0}$ is generically finite, then $\sigma^{(k)}:\ordbar_m\to(\R^2)^{\ot k}$ is generically finite for every $k\ge k_0$. \Cref{example: envelope m=2 k=3 iniettiva} shows that if $m=2$, then the value $k_0=3$ works. However, for $m=3$ this is no longer true, because $\dim(\ordbar_3)=6>5=\dim(\U_{2,3})$, hence $\sigma^{(3)}:\ordbar_3\to(\R^2)^{\ot 3}$ has positive dimensional fibers. 
\end{remark}



\section{Macaulay2 computations}\label{section: M2}

This last section collects all the \texttt{Macaulay2} \cite{M2} code that we used for our computations. To perform our computations, we used the package \texttt{PathSignatures} \cite{PathSignaturesSource}, see also \cite{amendola2025computing}.

\begin{example}
\label{example: N23 ha quattro componenti}  Here we verify that the 4 components of $\mathcal{N}_{2,3}$ 
are distinct. We define the matrices \texttt{Vst, Vst2, Vnes, Vnes2} containing the segments defining $\sigma^{(3)}(X) $ where $X$ is the piecewise linear path of either a standard or a nested 2-barcode.
Then, for each third signature tensor, we consider the parametrization of its entries, we look at the ideal defining the corresponding patch and we compare them. 
\begin{lstlisting}[language=code]
QQ[b_2,d_1,d_2];
Vst = matrix {{b_2, -b_2+d_1, 0}, {0, -b_2+d_1, d_2}}
Vst2 = matrix {{0, d_2, d_1-d_2}, {-b_2, d_2, 0}}
Vnes = matrix {{b_2, -b_2+d_2, d_1-d_2}, {0, -b_2+d_2, 0}}
Vnes2 = matrix {{0, d_1, 0}, {-b_2, d_1, -d_1+d_2}}
L = {Vst,Vst2,Vnes,Vnes2};
IL = apply(L,i->kernel tensorParametrization(sig(pwLinPath(i),3)));
for I in IL do print(betti mingens I);
R = ring IL_0;
IL = apply(IL,i->sub(i,R));
for i from 0 to 3 do for j from i+1 to 3 do print(IL#i==IL#j);
\end{lstlisting}
\end{example}

\begin{example}\label{example: eq in piu universale}
Consider the closure of the image under $\sigma^{(2)}\circ \iota_N$ of the patch
\[\{([0,d_1),[b_2,d_2),[b_3,d_3))\in\BBar_3\mid 0\leq b_2\leq b_3\leq d_2\leq d_1\leq d_3\}.
\]
The closure of this image is an irreducible component of $\NN_{3,2}\subseteq\mathbb R^3\otimes \mathbb R^3$ whose equations are computed using the following code 
\begin{lstlisting}[language=code]
m = 3; QQ[b_2..b_m,d_1..d_m];
V = matrix{{b_2,b_3-b_2,d_2-b_3,d_1-d_2,0},
    {0,b_3-b_2,d_2-b_3,0,0},
    {0,0,d_2-b_3,d_1-d_2,d_3-d_1}}
I = kernel tensorParametrization(sig(pwLinPath(V),2));
l = flatten entries vars ring I;
R = QQ[{l_0,l_3,l_4,l_2,l_7,l_1,l_5,l_6,l_8}];
f = map(R,ring I,apply(l,x->sub(x,R)));
(flatten entries mingens f(I))_6 
\end{lstlisting}
We used the change of basis \texttt{f} since the package \texttt{PathSignature} does not follow the lexicographic order for the variables of the tensor space,  which was implicitly used in \Cref{example:quartic}.
Further, we remark that the indices in the equation we found with \texttt{M2} are exchanged, meaning that $t_{(i,j)}\to t_{(j,i)}$ since \texttt{M2} works with transposed matrices.
\end{example}

\begin{example}\label{example: signature 3x3 for landscapes} 
We check that $\LL_{3,2}=\wedge^2\R^3$. The following code checks that the image of the patch
\[
0=b_1\le b_2\le \frac{d_1}{2}\le b_3\le \frac{d_1+b_2}{2}\le\frac{d_1+b_3}{2}\le\frac{d_2+b_2}{2}\le d_1\le\frac{d_2+b_3}{2}\le\frac{d_3+b_3}{2}\le d_2\le d_3
\]
has dimension 3
.
\begin{lstlisting}[language = code]
C = QQ[b_2,b_3,d_1,d_2,d_3];
V = matrix {{b_2, -b_2+(1/2)*d_1, -b_3+(1/2)*d_1, 
        -(1/2)*b_2+b_3-(1/2)*d_1, -(1/2)*b_2+(1/2)*b_3, 
        (1/2)*b_2-(1/2)*b_3-(1/2)*d_1+(1/2)*d_2, 
        (1/2)*b_2-d_1+(1/2)*d_2, -(1/2)*b_3+d_1-(1/2)*d_2,
        -(1/2)*d_2+(1/2)*d_3, (1/2)*b_3-d_2+(1/2)*d_3, d_2-d_3},
    {0, -b_2+(1/2)*d_1, b_3-(1/2)*d_1, (1/2)*b_2-b_3+(1/2)*d_1, 
    (1/2)*b_2-(1/2)*b_3, (1/2)*b_2-(1/2)*b_3-(1/2)*d_1+(1/2)*d_2, 
    -(1/2)*b_2+d_1-(1/2)*d_2, (1/2)*b_3-d_1+(1/2)*d_2, 
    (1/2)*d_2-(1/2)*d_3, (1/2)*b_3-d_2+(1/2)*d_3, 0}, 
{0, 0, 0, (1/2)*b_2-b_3+(1/2)*d_1, -(1/2)*b_2+(1/2)*b_3, 
    -(1/2)*b_2+(1/2)*b_3+(1/2)*d_1-(1/2)*d_2, 
    (1/2)*b_2-d_1+(1/2)*d_2, 0, 0, 0, 0}}
I = kernel tensorParametrization(sig(pwLinPath(V),2)); dim I
\end{lstlisting}
\end{example}

\begin{example}\label{example: signature 4x4 for landscapes}
We check that $\LL_{4,2}=\wedge^2\R^4$. The following code checks that the image of the patch
{\scriptsize \[
0=b_0 \le b_1 \le \frac{d_0}{2} \le b_2 \le \frac{d_0+b_1}{2} \le b_3 \le \frac{d_0+b_2}{2} \le \frac{d_0+b_3}{2} \le \frac{d_2+b_2}{2} \le d_0 \le \frac{d_2+b_3}{2} \le \frac{d_3+b_3}{2} \le \frac{d_1+b_1}{2} \le d_2 \le d_3 \le d_1.
\] }
has dimension 6
.
\begin{lstlisting}[language=code]
C = QQ[b_1,b_2,b_3,d_0,d_1,d_2,d_3];
V = matrix{
 { b_1, (1/2)*d_0 - b_1, (1/2)*d_0 - b_2, b_2 - (1/2)*d_0 - (1/2)*b_1, 
 b_3 - (1/2)*d_0 - (1/2)*b_1, (1/2)*d_0 + (1/2)*b_2 - b_3, (1/2)*b_3 - (1/2)*b_2,
 (1/2)*d_2 + (1/2)*b_2 - (1/2)*d_0 - (1/2)*b_3, d_0 - (1/2)*d_2 - (1/2)*b_2, 
   (1/2)*d_2 + (1/2)*b_3 - d_0, 
   (1/2)*d_3 - (1/2)*d_2, (1/2)*d_1 + (1/2)*b_1 - (1/2)*d_3 - (1/2)*b_3, 
   (1/2)*d_1 + (1/2)*b_1 - d_2,   d_2 - d_3, d_3 - d_1 },
 { 0,   (1/2)*d_0 - b_1, b_2 - (1/2)*d_0,  (1/2)*d_0 + (1/2)*b_1 - b_2, 
   (1/2)*d_0 + (1/2)*b_1 - b_3,   b_3 - (1/2)*d_0 - (1/2)*b_2, 
   (1/2)*b_3 - (1/2)*b_2,  (1/2)*d_2 + (1/2)*b_2 - (1/2)*d_0 - (1/2)*b_3, 
   -d_0 + (1/2)*d_2 + (1/2)*b_2,   d_0 - (1/2)*d_2 - (1/2)*b_3, (1/2)*d_3 - (1/2)*d_2, 
   (1/2)*d_3 + (1/2)*b_3 - (1/2)*d_1 - (1/2)*b_1, 
   (1/2)*d_1 + (1/2)*b_1 - d_2,  d_2 - d_3,   0 },
 { 0,  0, 0,  (1/2)*d_0 + (1/2)*b_1 - b_2, b_3 - (1/2)*d_0 - (1/2)*b_1, 
   (1/2)*d_0 + (1/2)*b_2 - b_3,  -(1/2)*b_3 + (1/2)*b_2, 
   (1/2)*d_2 + (1/2)*b_2 - (1/2)*d_0 - (1/2)*b_3,  d_0 - (1/2)*d_2 - (1/2)*b_2, 
   (1/2)*d_2 + (1/2)*b_3 - d_0,   -(1/2)*d_3 + (1/2)*d_2, 
   (1/2)*d_3 + (1/2)*b_3 - (1/2)*d_1 - (1/2)*b_1, 
   (1/2)*d_1 + (1/2)*b_1 - d_2,  0,   0 },
{ 0,  0, 0,  0,  0, (1/2)*d_0 + (1/2)*b_2 - b_3,  (1/2)*b_3 - (1/2)*b_2, 
   -(1/2)*d_2 -(1/2)*b_2 + (1/2)*d_0 + (1/2)*b_3,   -d_0 + (1/2)*d_2 + (1/2)*b_2, 
   0,  0,  0,  0,  0,  0 }};
I = kernel tensorParametrization(sig(pwLinPath(V),2)); dim I
\end{lstlisting}
\end{example}

\begin{example}\label{example L23}\label{example L24}\label{example: L25 e L26}
The following code computes the ideal defining $\LL_{2,3}$, $\LL_{2,4}$, $\LL_{2,5}$ and $\LL_{2,6}$ as the image of patch \eqref{item: 2landscape matrioska a sinistra}. 
\begin{lstlisting}[language = code]
QQ[b_2,d_1,d_2]; k = 4;
V = matrix {{ b_2,(b_2+d_2)/2-b_2,(d_1-d_2-b_2)/2,d_1/2-d_2, d_2-d_1},
{0,(b_2+d_2)/2-b_2, -(d_1-d_2-b_2)/2,d_1/2-d_2, 0}};
I = kernel tensorParametrization(sig(pwLinPath(V),k))); dim I
\end{lstlisting}
\end{example}

\begin{example}\label{example: envelope 112 e 122}
If $B=([b_1,d_1),[b_2,d_2))\in\ordbar_2$, then the code
\begin{lstlisting}[language=code]
m = 2; k = 3; QQ[b_1..b_m,d_1..d_m]; V = matrix{{b_1},{d_1}};
for i from 2 to m do( V=V|matrix{{b_i-b_(i-1)},{d_i-d_(i-1)}});
pos112 = ((tensorArray(sig(pwLinPath(V),k)))_2)_0_0_1
pos122 = ((tensorArray(sig(pwLinPath(V),k)))_2)_0_1_1    
\end{lstlisting}
computes that
\begin{align*}
6\sigma(\iota_E(B))_{1,1,2} & = b_2^2d_2+(b_1d_2-b_2d_1)(b_1+b_2) \mbox{ and }\\
6\sigma(\iota_E(B))_{1,2,2}&  =b_2d_2^2+(2d_2-d_1)(b_1d_2-b_2d_1).\end{align*}
\end{example}

\begin{example}\label{example: L24 non e' torica}
In this example we apply the change of basis from \cite{roughveronese} to the ideal defining $\LL_{2,4}$ and we see that it does not produce a binomial ideal. The defining ideal $I$ of $\LL_{2,4}$ is obtained as in \Cref{example L24} and we only present code to perform the change of basis. 
\begin{lstlisting}[language=code]
S = QQ[t_(1,1,1,1)..t_(2,2,2,2)];
l4 = apply({ 24*t_(1,1,1,1), 6*( t_(1,1,1,2)+t_(1,1,2,1)+t_(1,2,1,1)+t_(2,1,1,1) ),
          4*(t_(1,1,2,2)+ t_(1,2,1,2)+ t_(1,2,2,1)+t_(2,2,1,1)+t_(2,1,1,2)+t_(2,1,2,1)),
         6*( t_(1,2,2,2)+ t_(2,1,2,2)+t_(2,2,1,2)+t_(2,2,2,1) ), 24*t_(2,2,2,2),
          3*t_(1,1,1,2)+t_(1,1,2,1)-t_(1,2,1,1)-3*t_(2,1,1,1),
          2*t_(1,1,2,2)+t_(1,2,1,2)-t_(2,1,2,1)-2*t_(2,2,1,1),
          3*t_(1,2,2,2)+t_(2,1,2,2)-t_(2,2,1,2)-3*t_(2,2,2,1),
          1/2*(t_(1,1,1,2)-t_(1,1,2,1)-t_(1,2,1,1)+t_(2,1,1,1) ),
          1/3*( t_(1,1,2,2)+t_(2,1,1,2)+t_(2,2,1,1) )-1/6*( t_(1,2,1,2) +t_(2,1,2,1)+
          4*t_(1,2,2,1) ),
          1/3*( t_(1,1,2,2)+t_(1,2,2,1)+t_(2,2,1,1) )-1/6*( t_(1,2,1,2) +t_(2,1,2,1)+
          4*t_(2,1,1,2) ), 1/2*(  t_(1,2,2,2)-t_(2,1,2,2)-t_(2,2,1,2)+t_(2,2,2,1)),
          t_(1,1,2,2)-t_(1,2,2,1)-t_(2,1,1,2)+t_(2,2,1,1), 1/6*(t_(1,2,1,1)-t_(1,1,2,1)),
          1/6*( t_(1,1,2,2)-t_(1,2,1,2)+t_(2,1,2,1)-t_(2,2,1,1) ),
          1/6*(t_(2,2,1,2)-t_(2,1,2,2)) },i->sub(i,S));
phi = map(S,S,l4);
l = flatten entries vars ring I;
lOrdVars = {l_7, l_3, l_11, l_1, l_9, l_13, l_0, l_2, l_12, l_10, l_6, l_8, l_5, l_4};
psi = map(ring I,S, flatten {0, lOrdVars,0 });
newI = preimage(phi,(preimage(psi,I)))  
\end{lstlisting}
We remark that we had to reorder variables since the package \texttt{PathSignature} does not follow lexicographic order for variables of the tensor space.
\end{example}


\bibliographystyle{alpha}
\bibliography{persistentreferences.bib}

\end{document}